\documentclass[11pt]{amsart}
\usepackage{amsmath,amssymb,latexsym,esint,mathrsfs}
\usepackage{verbatim,wasysym}
\usepackage[left=2.7cm,right=2.7cm,top=2.9cm,bottom=2.9cm]{geometry}
\usepackage{microtype}
\usepackage{color,enumitem} 
\usepackage{graphicx} 
\usepackage[colorlinks=true,
urlcolor=green!45!black, 
citecolor=red,
linkcolor=blue,
linktocpage,
pdfpagelabels, 
bookmarksnumbered,
bookmarksopen]{hyperref}

\usepackage[english]{babel}
\usepackage{amsthm,mathtools}

\usepackage{orcidlink}
\newtheorem{lemma}{Lemma}[section]

\newtheorem{proposition}[lemma]{Proposition}
\newtheorem{theorem}[lemma]{Theorem}
\usepackage[dvipsnames]{xcolor} 
\usepackage[normalem]{ulem}

\theoremstyle{definition}

\newtheorem{remark}[lemma]{Remark}

\newtheorem{definition}[lemma]{Definition} 

\numberwithin{equation}{section}

\newcommand{\R}{\mathbb{R}}

\newcommand{\dist}{\operatorname{dist}}
\newcommand{\pr}{\operatorname{pr}}
\newcommand{\eps}{\varepsilon}
\def\norm#1{\|#1\|}

\patchcmd{\section}{\scshape}{\normalfont \Large \bfseries}{}{}
\patchcmd{\subsection}{\normalfont}{\normalfont \large}{}{}
\patchcmd{\subsection}{-.5em}{.5\linespacing}{}{}
\patchcmd{\subsubsection}{\normalfont}{\noindent \normalfont \large \bfseries \textit}{}{}
\patchcmd{\subsubsection}{-.5em}{.5\linespacing}{}{}

\usepackage[bibstyle =numeric, backend=biber, firstinits=true, backref=true, sortcites=true]{biblatex}

\DeclareFieldFormat{journaltitle}{#1} 
\DeclareFieldFormat[article]{title}{\mkbibemph{#1}} 
\DeclareFieldFormat[book]{title}{\mkbibquote{#1}} 
\renewbibmacro*{finentry}{%
	\setunit{\adddot\space}
	\iflistundef{pageref}
	{}
	{\printlist[pageref][-\value{listtotal}]{pageref}}}
\renewbibmacro*{pageref}{%
	\iflistundef{pageref}
	{}
	{}}
\DeclareFieldFormat{pages}{#1} 
\renewbibmacro{in:}{%
	\ifentrytype{article}{}{\printtext{\bibstring{in}\intitlepunct}}}
\DeclareFieldFormat[article]{volume}{#1} 
\DeclareFieldFormat[article]{number}{\mkbibparens{#1}} 
\DeclareFieldFormat[article]{year}{\mkbibparens{#1}} 
\renewbibmacro*{journal+issuetitle}{%
	\usebibmacro{journal}%
	\setunit*{\addspace}%
	\printfield{volume}%
	\setunit{\addspace}%
	\printfield{year}%
	\setunit{\addcomma\addspace}%
	\printfield{pages}%
	\newunit}
\DeclareFieldFormat{labelnumberwidth}{\mkbibbrackets{#1}} 
\DeclareFieldFormat{labelnumber}{#1} 
\renewbibmacro*{note+pages}{%
	\printfield{note}%
	\setunit{\bibpagespunct}}
\AtBeginBibliography{}
\bibliography{bibliografia}
\usepackage{pifont}                       
\usepackage{tikz}
\usetikzlibrary{arrows.meta,decorations.pathreplacing,calc}
\pgfdeclarelayer{bg}                      
\pgfdeclarelayer{conn}                    
\pgfsetlayers{bg,conn,main}
\newcommand{\dL}{2.2}
\newcommand{\dR}{3.8}
\newcommand{\thv}{0.4}
\newcommand{\xb}{4.4}                     
\pgfmathsetmacro{\bk}{\dL+\dR}
\pgfmathsetmacro{\Lk}{sqrt(\dL*sqrt(2)+\dR)}
\foreach \i in {1,...,10}{%
  \pgfmathsetmacro{\Lknew}{sqrt(\dL*sqrt(2-1/(\Lk*\Lk))+\dR)}%
  \global\let\Lk\Lknew}
\pgfmathsetmacro{\tk}{1-1/(\Lk*\Lk)}             
\pgfmathsetmacro{\Ia}{\dL-\dL*sqrt(1-\tk*\tk)}   
\pgfmathsetmacro{\Ib}{\dL+\dR*sqrt(1-\tk)}       
\pgfmathsetmacro{\phia}{asin(\tk)}               
\colorlet{cF2}{blue!70!black}       
\colorlet{cF1}{red!70!black}        
\colorlet{cH}{violet!80!black}      
\colorlet{cL}{teal!75!black}        
\colorlet{cT}{orange!90!black}      

\let\oldtocsection=\tocsection
\let\oldtocsubsection=\tocsubsection
\let\oldtocsubsubsection=\tocsubsubsection

\renewcommand{\tocsection}[2]{\hspace{0em}\oldtocsection{#1}{#2}}
\renewcommand{\tocsubsection}[2]{\hspace{1em}\oldtocsubsection{#1}{#2}}
\renewcommand{\tocsubsubsection}[2]{\hspace{2em}\oldtocsubsubsection{#1}{#2}}

\hypersetup{
  pdftitle={Best and worst concavity for the first eigenfunction},
  pdfauthor={Marco Gallo and Riccardo Moraschi}
}

\title{Best and worst concavity for the first eigenfunction}
\author[M. Gallo]{Marco Gallo \orcidlink{0000-0002-3141-9598}}
\author[R. Moraschi]{Riccardo Moraschi \orcidlink{0009-0001-6049-5362}}

\address[M. Gallo]{\newline\indent Università Cattolica del Sacro Cuore (Dipartimento di Matematica e Fisica)
	\newline\indent
	Italy, Brescia, BS, Via della Garzetta 48, 25133}
\email{\href{mailto:marco.gallo1@unicatt.it}{marco.gallo1@unicatt.it}}

\address[R. Moraschi]{\newline\indent Università degli Studi di Pavia (Dipartimento di Matematica)
	\newline\indent
	Italy, Pavia, PV, Via Ferrata 1, 27100}
\email{\href{mailto:r.moraschi1@campus.unimib.it}{r.moraschi1@campus.unimib.it}}

\begin{document}

\begin{abstract}
Let $\Omega \subset \mathbb{R}^2$ be a convex, bounded domain, and let $u_{\Omega}$ be the first eigenfunction of the Laplace operator with Dirichlet boundary condition:
$$-\Delta u_{\Omega} = \lambda_1 u_{\Omega} \quad \hbox{in $\Omega$}, \qquad u_{\Omega}=0 \quad \hbox{on $\partial \Omega$}.$$
It is well known that $u_{\Omega}$ is $\log$-concave but never concave; moreover, in some $\Omega$, $u_{\Omega}^{\alpha}$ is concave for some $\alpha \in (0,1)$. In this paper we study minimization and maximization properties of the concavity function $\mathcal{C}_{u_{\Omega}}(x,y,\lambda):=u_{\Omega}\bigl(\lambda x+(1-\lambda)y\bigr)-\lambda u_{\Omega}(x)-(1-\lambda)u_{\Omega}(y)$ with respect to $\Omega$, and of $\mathcal{C}_{u_{\Omega}^{\alpha}}$ as well. As a consequence, we make a small step towards Lindqvist's conjecture \cite{Lind94}, showing that the \lq\lq best $\alpha$" is indeed achieved by some domain $\Omega$. Finally, we establish a sharp threshold in $\alpha$ for precompactness properties of maximizing sequences.
\end{abstract}

\subjclass[2020]{{%
26B25, 
35B09, 
35E10, 
35J05, 
35P05, 
49J45, 
49Q10, 
52A10, 
52A40. 
}}

\keywords{{First Laplace eigenfunction, Dirichlet boundary condition, Convex planar domains, Power concavity of solutions, Shape optimization, Compactness in Hausdorff convergence, Thin domains asymptotics.
}}

\maketitle

\begin{center}
\begin{minipage}{12cm}
		\small
		\tableofcontents
\end{minipage}
\end{center}

\section{Introduction}

Let \(\Omega\subset\mathbb R^{d}\), $d\geq 2$, be an open bounded convex domain, and let \(u_\Omega\) be its positive first Dirichlet eigenfunction
\begin{equation*}
    \begin{cases}
        -\Delta u_\Omega = \lambda_1(\Omega) u_\Omega & \text{in } \Omega, \\
        u_\Omega = 0 & \text{on } \partial\Omega,
    \end{cases}
\end{equation*}
normalized by
\begin{equation}\label{eq_norm_uOmega}
    \max_{\overline{\Omega}} u_\Omega = 1.
\end{equation}
Concavity of $u_{\Omega}$ is never achieved \cite[Remark 4.1]{AAGS24} (see also Lemma \ref{lem_no_concav} for a proof independent of the regularity of $\Omega$). 
On the other hand, in \cite{BrascampLieb} the authors showed that the solution is always $\log$-concave, i.e. $\log(u_{\Omega})$ is concave. 
In between, one may wonder if $u_{\Omega}$ is $\alpha$-concave for some  $\alpha \in (0,1)$, i.e. $u_{\Omega}^{\alpha}$ is concave; notice that $\log$-concavity can be understood as $0$-concavity. This is the case of some $\Omega$ (for instance, the ball or the rectangle), even if a value $\alpha>0$ uniform w.r.t. $\Omega$ cannot be achieved 
\cite[Section 7, Theorem 15]{KenningtonThesis}, 
\cite[pp.~328--329]{BerhanuGladialiPorru}; such a question has been positively addressed very recently \cite{LuTuerkoen}. We refer to \cite{GaSq24, kennington} and references therein for broader introductions on concavity properties in PDEs. %
Let us mention also that, recently, it has been proved in \cite{CrastaFragala, QinSunWang} 
that $u$ is $\beta$-log concave for any $\beta \in (0,\frac{1}{2}]$, in the sense that $-(-\log(\kappa u_{\Omega}))^{\beta}$ is concave for some $\kappa=\kappa(\Omega, \beta)$ small; this property lies in between $\log$-concavity and power concavity.

Since $u_\Omega$ is never concave, it is natural to ask on which domains it is ``closer to concavity
'' and on which it is ``farther from concavity
''. 
To make this precise we need a way to measure how far a function is from being concave, and for this purpose we rely on the concavity function, defined below. We will address the same questions also for the powers $u_\Omega^\alpha$.

From now on let us consider $\alpha\in(0,1]$. Then for any convex, bounded domain 
$\Omega \subset \R^d$, \(x,y\in\overline{\Omega}\) and \(\lambda\in[0,1]\), we define the \emph{concavity function} \cite{Korevaar, kennington}
\[
    \mathcal{C}_{v}(x,y,\lambda):=v\bigl(\lambda x+(1-\lambda)y\bigr)-\lambda v(x)-(1-\lambda)v(y),
\]
and the functional
\[
    \mathcal{I}^\alpha(\Omega):=\inf_{x,y\in\overline{\Omega},\ \lambda\in[0,1]}\mathcal{C}_{u^\alpha_\Omega}(x,y,\lambda);
\]
we also write $\mathcal{I}:=\mathcal{I}^1$. 
We see clearly that $u_{\Omega}$ is $\alpha$-concave if and only if $\mathcal{I}^\alpha(\Omega) = 0$, and smaller values of $\mathcal{I}^\alpha(\Omega)$ correspond to eigenfunctions farther from $\alpha$-concavity. 
We recall that $\alpha$-concavity is monotone in $\alpha$: if $u_\Omega$ is $\alpha$-concave, then it is $\beta$-concave for every $\beta\leq\alpha$. Thus, being $u_\Omega$ $0$-concave, it is $\alpha$-concave for every $\alpha\leq0$ (see \cite{kennington} for definition), and that is why we focus on $\alpha \in (0,1]$.
Once the volume of $\Omega$ is fixed, some questions arise:

\begin{enumerate}
    \item On which domain is $u_\Omega$ the least concave? That is, does $\mathcal{I}(\Omega)$ admit a minimum, 
    a ``worst domain''?
    \item On which domain is $u_\Omega$ the most concave? That is, does $\mathcal{I}(\Omega)$ admit a maximum, 
    a ``best domain''?
    \item Can the previous questions be extended to $\mathcal{I}^{\alpha}$ for $\alpha\in(0,1)$?
\end{enumerate}


We will set our questions and answers in the plane $d=2$.
 We will see that the first question has a negative answer, unless we restrict to domains contained in a fixed box, while the second one has a positive answer; both answers hold for every $\alpha\in(0,1]$.

\begin{theorem}[Worst domains do not exist] \label{thm:min not exists}
 Let $\alpha\in(0,1]$. Then the minimization problem
    \begin{equation*}
    \inf \bigg\{ \mathcal{I}^\alpha(\Omega)
    : \Omega \subseteq \R^2, \, |\Omega| = 1, \, \Omega \text{ convex}, \; \text{open} \bigg\},    \end{equation*}
    does not admit a minimizer, and its infimum is equal to $-1$. Moreover, every minimizing sequence $(\Omega_n)_n$ satisfies $\operatorname{diam}(\Omega_n)\to+\infty$. 
\end{theorem}

\begin{remark}
Let us define $$\mathcal{I}^0(\Omega):=\inf_{x,y\in{\Omega},\ \lambda\in[0,1]}\mathcal{C}_{\log u_\Omega}(x,y,\lambda).$$ 
Despite for all $x,y\in \Omega$ such that $u(x),u(y)\ne0$ it holds \[\frac{1}{\alpha} \mathcal{C}_{u^{\alpha}}(x,y,\lambda) \to \mathcal{C}_{\log(u)}(x,y,\lambda)\quad \text{as }\alpha\to 0^+,\]
we observe that the function
\[\alpha\in[0,1]\to
\begin{cases}
\displaystyle\frac1\alpha\inf_\Omega \mathcal{I}^\alpha(\Omega),&\alpha>0,\\[4pt]
\displaystyle\inf_\Omega \mathcal{I}^0(\Omega),&\alpha=0.
\end{cases}\]
 is discontinuous at $0$. Indeed by Theorem \ref{thm:min not exists} and  since the first eigenfunction is $\log$-concave for every domain,  it holds
\begin{align*}
    \frac{1}{\alpha}&\inf \bigg\{ \mathcal{I}^\alpha(\Omega)
    : \Omega \subseteq \R^2, \, |\Omega| = 1, \, \Omega \text{ convex}, \; \text{open} \bigg\}\\&=-\frac{1}{\alpha}\to-\infty \ne0=\inf \bigg\{ \mathcal{I}^0(\Omega)
    : \Omega \subseteq \R^2, \, |\Omega| = 1, \, \Omega \text{ convex}, \; \text{open} \bigg\}.
\end{align*}
\end{remark}

\begin{theorem}[Worst domains exist in a box] \label{thm:box_minimization}
Let $\alpha\in(0,1]$ and $D\subset\R^2$ be a bounded open set containing at least one convex open set of unit area and such that $\operatorname{int}(\overline{D})=D$. Then the minimization problem
\begin{equation}\label{eq: minimization in a box_1}
    \inf \bigg\{ \mathcal{I}^\alpha(\Omega) 
    : \Omega \subseteq D, \, |\Omega| = 1, \, \Omega \text{ convex}, \; \text{open} \bigg\},
\end{equation}
    admits a minimizer.
\end{theorem}

\begin{remark}
We notice that the outcomes of Theorems \ref{thm:min not exists} and \ref{thm:box_minimization} 
hold in any dimension $d \geq 2$. 
Regarding Theorem \ref{thm:min not exists}, indeed, 
we can reason in this way: 
if $(\Omega_n)_n \subset \R^2$ is such that $\mathcal{I}^{\alpha}(\Omega_n)\to -1$, then $|\Omega_n \times (0,1)^{d-2}|=|\Omega_n|=1$ and $\mathcal{I}^{\alpha}(\Omega_n \times (0,1)^{d-2}) \leq \mathcal{I}^{\alpha}(\Omega_n) \to -1$ which cannot be a minimum, since $\mathcal{I}^{\alpha}(\Omega)>-1$ for any $\Omega \subset \R^d$.
See also Remark \ref{rem_gener_sec2_tod}.
\end{remark}

\begin{theorem}[Best domains exist] \label{thm:existence_sup_inf}
 Let $\alpha\in(0,1]$. Then the maximization problem
    \begin{equation}\label{eq:problema del sup}
    \sup \bigg\{ \mathcal{I}^\alpha(\Omega)
    : \Omega \subseteq \R^2, \, |\Omega| = 1, \, \Omega \text{ convex}, \; \text{open} \bigg\},    \end{equation}
    admits a maximizer.
\end{theorem}

To present our next result, we recall 
the monotonicity of $\alpha$-concavity in $\alpha$: it is natural, thus, to look for the largest such $\alpha$.
When $\Omega$ is the ball, such an $\alpha$ -- whose best value we denote by $\alpha_{Ball}$ -- 
has been estimated numerically, by means of Bessel functions, as $\alpha _{Ball}\approx 0.9457984$ (see \cite[p.229]{Lind94}) when $d=2$; a less precise, but more explicit, value (which can be suitably generalized to any dimension and to $p$-Laplace operators) computed in \cite{Lind94} is $\alpha_{Ball} > \frac{2+\sqrt{3}}{4}\approx 0.933$.
%

In \cite{Lind94}, the author conjectures that the ball is the (or, at least, a) domain where the exponent $\alpha$ is the best one can hope for. 
  In the present paper we do not give an answer to Lindqvist's conjecture, but, as a corollary of Theorem \ref{thm:existence_sup_inf}, we prove the existence of the optimal 
$\Omega^*$ for which $u_{\Omega^*}$ is $\alpha^*$-concave, being $\alpha^*$ the optimal exponent (see \eqref{eq:definition alpha*} below).

\begin{theorem}[On Lindqvist's conjecture]\label{thm:lindqvist conjecture}
Let
\begin{equation}\label{eq:definition alpha*}
    \alpha^*:= \sup \Big\{ \alpha \in (0,1] \mid \hbox{there exists $\Omega \subset \R^2$, open, convex, bounded, s.t. $u_{\Omega}$ is $\alpha$-concave}\Big\}.
\end{equation}
Then $\alpha^*$ is attained, i.e. there exists $\Omega^*\subset \R^2$ (open, convex, bounded) such that $u_{\Omega^*}$ is $\alpha^*$-concave. Moreover \[\frac{2+\sqrt{3}}{4}<\alpha_{Ball}\leq\alpha^*<1.\]
\end{theorem}
We highlight that Lindqvist's conjecture is indeed showing that $\alpha^*=\alpha_{Ball}$ (or, in a more rigid sense, $\Omega^*$ is the ball), 
which is far from trivial. 
A kind of suggestion that the ball is indeed the best domain is given by the fact that Schwarz symmetrization improves concavity properties (see Proposition \ref{prop:schwarz}): on the other hand, since the Schwarz symmetrization of an eigenfunction is not (and not closely related) to the eigenfunction in the ball, this instance is far from the actual proof of the conjecture. 



Let us mention that, in a forthcoming paper \cite{GM-Lind}, we prove Lindqvist's conjecture in the plane, showing that the ball is indeed the optimal domain.

\smallskip

Our last result concerns the compactness issue:  
when $\alpha\leq \alpha_{Ball}$, the proof of Theorem \ref{thm:existence_sup_inf} is straightforward, being the ball a maximizer. Instead, when $\alpha>\alpha_{Ball}$, a key passage is ruling out elongating domains, that is, 
showing that maximizing sequences (up to translations and dilations) cannot collapse to a segment; or, equivalently, that they are \emph{precompact} in the set of nondegenerate domains.
This leads to a natural question: for which exponents $\alpha$ are maximizing sequences precompact? Precompactness fails for $\alpha \leq \frac{1}{2}$, since collapsing rectangles provide a counterexample (actually, they provide an example of non-precompact \emph{maximizers}). The following result shows that
$\alpha = \frac{1}{2}$ is the sharp threshold for precompactness.
\begin{theorem}[Sharp precompactness threshold] \label{thm_precompact_threshold}
Let $\alpha\in(1/2,1]$. Then, up to diameter normalization and translations, every maximizing sequence for \eqref{eq:problema del sup} 
is precompact in the class of nondegenerate domains. The threshold $1/2$ is sharp.
\end{theorem}

\smallskip

The techniques of the proofs are the following. 
For Theorem \ref{thm:min not exists}, we construct an explicit family $(\Omega_n)_n$ 
(given by triangles), and exploit an asymptotic analysis given by \cite{GrieserJerison98}, which in turn deeply relies on the $2$-dimensional setting. 
For Theorem \ref{thm:box_minimization}, we rely on stability properties of eigenfunctions, based in particular on the stability of the first eigenvalue with respect to the $\gamma$-convergence.
To show Theorem \ref{thm:existence_sup_inf}, we need again a fine asymptotic analysis to exclude (this time, general) elongating domains, which is based on \cite{GrieserJerison98}, comparison principles and a proper splitting of the domains, together with a pointwise estimate deduced by the improved log-concavity by \cite{AndrewsClutterbuck}; standard compactness arguments conclude the proof; a similar analysis is pursued in Theorem \ref{thm_precompact_threshold}.
Theorem \ref{thm:lindqvist conjecture}, finally, is a consequence of the previous results and continuity properties with respect to $\alpha$.

\smallskip

Apart from Lindqvist's problem, it would be interesting also to study the minimizer 
in the box: when $D$ is convex, we conjecture that its diameter coincides  with the diameter of $D$; the regularity of the minimizer is interesting as well. An additional, nontrivial, problem would be the generalization of the results to arbitrary dimensions $d\geq 2$.

\smallskip

The paper is organized as follows.
In Section \ref{sec_prelimin} we show that the eigenfunction is never concave (improving previous results to the case of general convex $\Omega$), some continuity property with respect to $\alpha$, and precompactness in a box, which imply Theorem \ref{thm:box_minimization}.
Next, Sections \ref{sec_worst_not_exist}, 
\ref{sec_best_exist} and \ref{sec_precompact} are dedicated to the proofs, respectively, of Theorems \ref{thm:min not exists}, \ref{thm:existence_sup_inf} and \ref{thm_precompact_threshold}. Finally, in Section \ref{sec_lind} we deduce Theorem \ref{thm:lindqvist conjecture} as a straightforward consequence of the previous results, and we show that symmetrization improves concavity properties as a side result.

\section{Some properties of \texorpdfstring{$\mathcal{I}^{\alpha}$}{I-alpha}} 
\label{sec_prelimin}

We begin by showing that the first eigenfunction cannot be concave on any convex domain. 
This fact was already known when $\Omega$ admits a point of positive curvature (see \cite[Remark 4.1]{AAGS24}), and it can be deduced as well when $\partial \Omega$ contains a corner 
(by asymptotic comparison with the eigenfunction in the cone). We give here a unified proof which does not require additional assumptions on $\partial\Omega$.

\begin{lemma}
\label{lem_no_concav}
    Let $\Omega \subset \R^2$ be a convex, bounded, open domain. Let $u\in C^2(\Omega) \cap C(\overline{\Omega})$ be a solution of
    $$\begin{cases}
        -\Delta u = f(u) & \quad \hbox{in $\Omega$}, \\
        u>0 & \quad \hbox{in $\Omega$}, \\
        u=0 & \quad \hbox{on $\partial \Omega$},
    \end{cases}$$
    where $f: \R \to \R$, $f(0)=0$, $f$ continuous at $0$. Then $u$ is not concave.
\end{lemma}

\begin{proof}
Fixed a point inside $\Omega$, let us consider the  smallest ball, centered in such a point, and containing $\Omega$, thus touching its boundary in (at least) a point $P$; w.l.o.g., we can assume $P=(0,0)$ and $\Omega \subset B_R((0,R))$. We will exploit that $\partial \Omega$ squeezes in a controlled way near $P$ (in particular, it cannot be flat). We observe that
    $$\overline{\Omega}\subset \{y \geq 0\}, \qquad \overline{\Omega} \cap \{y=0\} = \{P\}.$$
   We can thus pick and fix a point
    $$Q = (x', y') \in \Omega \cap \{y>0\}.$$
    Let now $t>0$ be small, in particular such that $t<y'$. 
    Define
    $$I_t:= \pr_1\big( \Omega \cap \{y=t\}\big)  = 
    \big\{ x \in \R \mid (x,t) \in \Omega\big\}.$$
    It is straightforward to see that $I_t$ is an open interval and
    $$\partial I_t = \big\{ x \in \R \mid (x,t) \in \partial \Omega\big\}, \qquad |I_t| \leq 2 \sqrt{2Rt- t^2}.$$
    Consider
    $$x \in I_t \mapsto u(x,t);$$
    this map is clearly $C^2$ and vanishes on $\partial I_t$.
    Assume by contradiction that $u$ is concave. We observe that, in such assumption, the equation, evaluated near the boundary, implies that both $u_{xx}$ and $u_{yy}$ should be close to zero, otherwise they would have opposite signs and thus one of the two must be positive. We thus evaluate $u_{xx}$; %
    exploiting that the map above is concave and zero on the boundary, a straightforward 
    property implies the existence of a $\xi_t \in I_t$ such that
    $$u_{xx}(\xi_t, t) \leq  - C\frac{\max_{I_t} u(\cdot, t)}{|I_t|^2}$$
    for some $C>0$ independent of $t$.
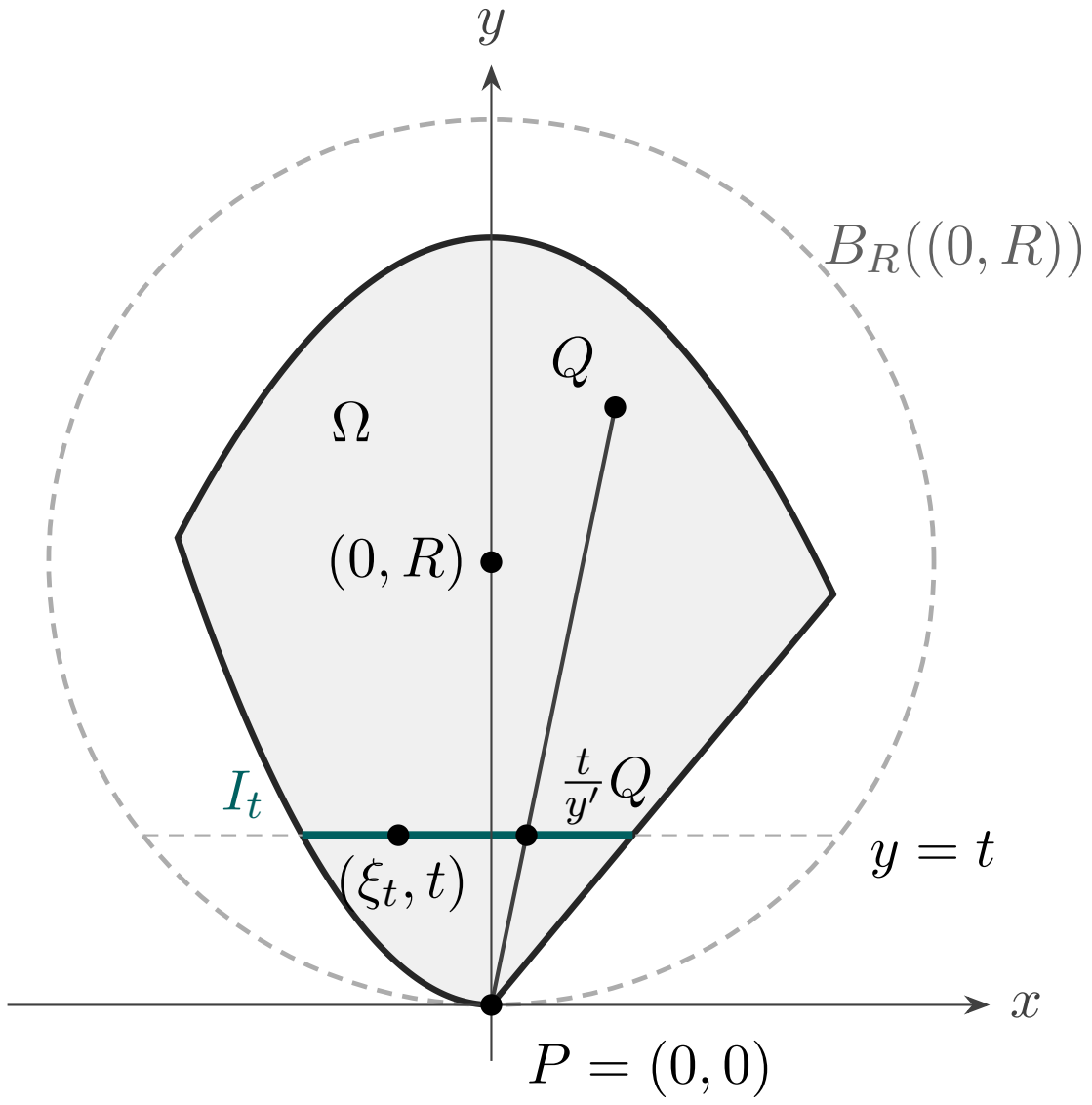
\begin{figure}[htbp]
\centering

\begin{tikzpicture}[
    scale=1, transform shape,
    x=1cm, y=1cm,
    axis/.style={-{Stealth[length=5pt]}, black!75},
    dot/.style={
        circle, fill=black,
        inner sep=0pt, minimum size=4.2pt
    },
    boundary/.style={very thick, black!85},
    auxiliary/.style={densely dashed, gray!65},
]
    \pgfmathsetmacro{\xleft}{-sqrt(5.2/1.15)}
    \pgfmathsetmacro{\xright}{(-1.2+sqrt(1.44+9.36))/0.9}
    \pgfmathsetmacro{\tval}{1.15}
    \pgfmathsetmacro{\ileft}{-sqrt(\tval/0.7)}
    \pgfmathsetmacro{\iright}{\tval/1.2}
    \pgfmathsetmacro{\chord}{sqrt(6*\tval-\tval*\tval)}

    \coordinate (P) at (0,0);
    \coordinate (O) at (0,3);
    \coordinate (Q) at (0.84,4.05);
    \coordinate (Z) at ({0.84*\tval/4.05},\tval);
    \coordinate (Xi) at (-0.63,\tval);

    \draw[auxiliary, line width=0.9pt]
        (O) circle[radius=3cm];

    \fill[gray!12]
      (P) -- (\xright,{1.2*\xright})
      -- plot[domain=\xright:\xleft,samples=120]
          (\x,{5.2-0.45*\x*\x})
      -- plot[domain=\xleft:0,samples=85]
          (\x,{0.7*\x*\x}) -- cycle;

    \draw[boundary]
      (P) -- (\xright,{1.2*\xright})
      -- plot[domain=\xright:\xleft,samples=120]
          (\x,{5.2-0.45*\x*\x})
      -- plot[domain=\xleft:0,samples=85]
          (\x,{0.7*\x*\x});

    \draw[auxiliary]
        (-\chord,\tval) -- (\chord,\tval);

    \draw[cL, ultra thick]
        (\ileft,\tval) -- (\iright,\tval);

    \draw[black!75, thick] (P) -- (Q);

    \draw[axis]
        (-3.28,0) -- (3.38,0) node[right] {$x$};

    \draw[axis]
        (0,-0.38) -- (0,6.37) node[above] {$y$};

    \node[dot] at (P) {};
    \node[dot] at (O) {};
    \node[dot] at (Q) {};
    \node[dot] at (Z) {};
    \node[dot] at (Xi) {};

    \node[below right=3pt] at (P) {$P=(0,0)$};
    \node[above left=0.0pt] at (Q) {$Q$};

    \node[anchor=east]
        at (-0.03,3.00) {$(0,R)$};

    \node at (-0.95,3.95) {$\Omega$};

    \node[anchor=west, gray!75!black]
        at (2.11,5.12) {$B_R((0,R))$};

    \node[cL, anchor=south east]
        at (-1.40,1.13) {$I_t$};

    \node[anchor=west]
        at (2.43,1.02) {$y=t$};

    \node[anchor=north east]
        at (-0.02,1.15) {$(\xi_t,t)$};

    \node[anchor=west]
        at (0.32,1.48) {$\frac{t}{y'} Q$};

\end{tikzpicture}

\caption{Geometric configuration in the proof
of Lemma~\ref{lem_no_concav}.}
\label{fig:nonconcav}

\end{figure}
    To estimate $\max_{I_t} u(\cdot, t)$, we exploit that $u$ is concave on $[P,Q]$, and in particular that its growth near the boundary must be at least linear (in $t$). Indeed, being $P=(0,0) \in \partial \Omega$, $Q=(x',y') \in \Omega$ and $t<y'$ we have $\frac{t}{y'} Q \in \Omega \cap \{y=t\}$ and hence, since $u(P)=0$,
    $$\max_{I_t} u(\cdot,t) \geq u\left( \frac{t}{y'} Q\right) \geq \frac{t}{y'} u(Q). $$
    As a consequence (recall $t<y'<2R$)
    $$u_{xx}(\xi_t,t) \leq - C \frac{ \frac{t}{y'} u(Q)}{ 4 (2Rt-t^2)} \leq  - C' \frac{u(Q)}{y'}<0,$$
    with $C'=C'(R)$, thus
    $$u_{yy}(\xi_t,t) = -u_{xx}(\xi_t,t)  -f(u(\xi_t,t)) \geq C'\frac{u(Q)}{y'}  -f(u(\xi_t,t)).  $$
    Since $(\xi_t, t) \to P$ as $t\to 0$ and $f(u) \to f(0)=0$ as $u\to 0$, we obtain
    $$u_{yy}(\xi_t,t) \geq \frac{C'}{2}\frac{u(Q)}{y'}>0 $$
    for $t$ small, which is impossible since $u$ is concave.
\end{proof}

We apply the previous result to get the following estimate. 

\begin{proposition}\label{prop:-1<I<0}
Let $\alpha\in (0,1]$. Then for any bounded, convex, open domain $\Omega$ it holds $$-1<\mathcal{I}^\alpha(\Omega)\leq0.$$
Moreover if $\alpha=1$, then $-1<\mathcal{I}(\Omega)<0.$ 
\end{proposition}

\begin{proof} 
    The lower bound is a direct consequence of the normalization and the boundary condition: indeed, exploiting that
    $$u^\alpha\bigl(\lambda x+(1-\lambda)y\bigr)\geq 0, \qquad u^\alpha(x), u^\alpha(y) \leq \max_{\Omega} u^\alpha =1$$
    we obtain $ \mathcal{C}_{u^\alpha}(x,y,\lambda)\geq -1$. To get the equality, since $\mathcal{C}_{u_{\Omega}^{\alpha}}$ 
    is defined on a compact set, it must be $u^\alpha(x)=u^\alpha(y)= 1$ and $u^\alpha\bigl(\lambda x+(1-\lambda)y\bigr)=0$, which force $x,y \in \Omega$ and $\lambda x + (1-\lambda) y  \in \partial \Omega$, which in turn is not possible by convexity of $\Omega$.
    
    Finally, since $\mathcal{C}_{u^\alpha}(x,y,0)=0$, $\mathcal{I}^\alpha(\Omega)\leq 0$; if $\alpha=1$, then $\mathcal{I}(\Omega)<0$ by Lemma \ref{lem_no_concav}.
\end{proof}

Let us now prove the continuity of $\mathcal{I}^\alpha$ with respect to Hausdorff convergence. 

\begin{lemma}\label{le:I(Omega) continuous wrt Hausdorff}
 Let $(\Omega_n)_n$ be a sequence of bounded open convex domains 
 and $\Omega\neq \emptyset$ be an open convex bounded domain. 
 Suppose $\overline{\Omega_n}$ Hausdorff converge to $\overline\Omega$. Then $\mathcal{I}^{\alpha}(\Omega_n)\to\mathcal{I}^{\alpha}(\Omega)$.
\end{lemma}
\begin{proof}
   Since  $\Omega$ is bounded, there exists a ball $B_R$ such that $\Omega$ is compactly contained therein, and by 
    Hausdorff convergence, $\Omega_n\subseteq B_R$ for $n$ big enough.  Then by \cite[Theorem 2.3.17]{Henrot}, $\Omega_n$ $\gamma$-converge to $\Omega$ and in particular $\lambda_1(\Omega_n)$ converge to $\lambda_1(\Omega)$.
    Extending trivially $u_{\Omega_n}$ to $B_R$,
let us now prove that $\nabla u_{\Omega_n} $ weakly converge in $L^2(B_R)$ to  $\nabla u_\Omega$ and $u_{\Omega_n}$ converge in $L^2(B_R)$ to $ u_\Omega$. Indeed, the weak formulation yields
\begin{equation*}
    \int_{\Omega_n} \nabla u_{\Omega_n} \cdot \nabla \phi \, dx = \lambda_1(\Omega_n) \int_{\Omega_n} u_{\Omega_n} \phi \, dx \quad \forall \phi \in H^1_0(\Omega_n). 
\end{equation*}
Taking $\phi = u_{\Omega_n}$, we obtain
\begin{equation*}
    \int_{\Omega_n} |\nabla u_{\Omega_n}|^2 \, dx \le \lambda_1(\Omega_n)|B_R|,
\end{equation*}
where we used the fact that $\int_{\Omega_n} u_{\Omega_n}^2 \, dx \le \|u_{\Omega_n}\|_{L^\infty(\Omega_n)}^2 |\Omega_n| \le |B_R|$. 

Consequently, there exists $v \in H_0^1(B_R)$ such that $\nabla u_{\Omega_n} \rightharpoonup \nabla v$ and $u_{\Omega_n} \to v$ in $L^2(B_R)$, up to a subsequence.
Furthermore, since $\gamma$-convergence is equivalent to Mosco convergence (see \cite[Theorem 2.3.10]{Henrot}), 
 $v \in H_0^1(\Omega)$ and 
again by Mosco convergence, for any $\phi \in H_0^1(\Omega)$ there exists a sequence $\phi_n \in H_0^1(\Omega_n)$ such that $\phi_n \to \phi$ in $H_0^1(B_R)$. Therefore, passing to the limit in
\begin{equation*}
    \int_{B_R} \nabla u_{\Omega_n} \cdot \nabla \phi_n \, dx = \lambda_1(\Omega_n) \int_{B_R} u_{\Omega_n} \phi_n \, dx,
\end{equation*}
we obtain that
\begin{equation*}
    \int_{B_R} \nabla v \cdot \nabla \phi \, dx = \lambda_1(\Omega) \int_{B_R} v \phi \, dx.
\end{equation*}
By standard regularity properties (see \cite[Theorem 8.29]{GilbargTrudinger}), we have the uniform bound
\begin{equation*}
    \|u_{\Omega_n}\|_{C^{0,\gamma}({\Omega}_n)} \leq C,
\end{equation*}
for 
constants $\gamma,C > 0$ independent of $n$. Observe that the convexity of the set is sufficient to apply the previous estimates. Let us prove that these H\"older estimates also hold in $B_R$. Let $x \in \mathbb{R}^2 \setminus \Omega_n$ and $y \in \Omega_n$. Then there exists $z \in \partial\Omega_n \cap [x,y]$ such that $u_{\Omega_n}(z) = 0$. Hence,
\begin{equation*}
    |u_{\Omega_n}(x) - u_{\Omega_n}(y)| \le |u_{\Omega_n}(x) - u_{\Omega_n}(z)| + |u_{\Omega_n}(z) - u_{\Omega_n}(y)| \le C|y-z|^\gamma \le C|x-y|^\gamma.
\end{equation*}
Thus, $\|u_{\Omega_n}\|_{C^{0,\gamma
}(\overline{B_R})} \le C$. By the Ascoli-Arzel\`a theorem, $u_{\Omega_n}$ converges uniformly (up to a subsequence) to $v$ in $B_R$. This implies that $\|v\|_{L^\infty(\Omega)} = 1$, so $v$ is the first eigenfunction on $\Omega$, confirming $v = u_\Omega$; the convergence of the whole sequence is straightforward.

Finally, let us consider a subsequence $\mathcal{I}^\alpha(\Omega_{n_j})\to\liminf_n \mathcal{I}^\alpha(\Omega_n)$. Then, up to a subsequence, since $\overline{\Omega_n}$ is compact, there exist $x_n, y_n \in \overline{\Omega_n}$ and $\lambda_n \in [0,1]$ such that
\begin{equation*}
   \inf \Big\{ \mathcal{C}_{u^\alpha_{\Omega_n}}(x,y,\lambda) :  (x,y,\lambda) \in \overline{\Omega_n} \times \overline{\Omega_n} \times [0,1] \Big\}= \mathcal{C}_{u^\alpha_{\Omega_n}}(x_n,y_n,\lambda_n).
\end{equation*}
Up to a subsequence, $x_n \to x$, $y_n \to y$, and $\lambda_n \to \lambda$ for some $(x,y,\lambda) \in \overline{\Omega} \times \overline{\Omega} \times [0,1]$.
Since
\begin{equation*}
    |u_{\Omega_n}(x_n) - u_\Omega(x)| \le |u_{\Omega_n}(x_n) - u_{\Omega_n}(x)| + |u_{\Omega_n}(x) - u_\Omega(x)|\leq C|x_n-x|^\gamma+ |u_{\Omega_n}(x) - u_\Omega(x)|,
\end{equation*}
then we obtain $u_{\Omega_n}(x_n) \to u_\Omega(x)$ by uniform convergence.
Therefore $u^\alpha_{\Omega_n}(x_n) \to u^\alpha_\Omega(x)$ and so
\begin{equation*}
    \mathcal{C}_{u^\alpha_\Omega}(x,y,\lambda) = \lim_{n \to \infty} \mathcal{C}_{u^\alpha_{\Omega_n}}(x_n,y_n,\lambda_n) 
\end{equation*}
and this implies that $\mathcal{I}^\alpha(\Omega)\le\liminf_n\mathcal{I}^\alpha(\Omega_n)$. Finally let us consider $(\tilde x,\tilde y,\tilde \lambda) $ to be a minimum point for $\mathcal{I}^\alpha(\Omega)$. Then there exists a sequence $(\tilde x_n,\tilde y_n,\tilde \lambda_n)\in \overline{\Omega_n}\times \overline{\Omega_n} \times [0,1]$ that converge to $(\tilde x,\tilde y,\tilde \lambda)$, and 
by uniform convergence \begin{equation*}
   \mathcal{I}^\alpha(\Omega)= \mathcal{C}_{u_\Omega^{\alpha}}(\tilde x,\tilde y,\tilde \lambda) = \lim_{n \to \infty} \mathcal{C}_{u_{\Omega_n}^{\alpha}}(\tilde x_n,\tilde y_n,\tilde \lambda_n)\geq \limsup_{n \to \infty}\mathcal{I}^\alpha(\Omega_n).\qedhere
\end{equation*} 
\end{proof}

We now prove that, once the admissible sets are constrained to lie in a box, the existence of both a minimizer and a maximizer of $\mathcal{I}^\alpha$ is a direct consequence of Lemma~\ref{le:I(Omega) continuous wrt Hausdorff}. This also shows that, to deal with the problem in the whole $\mathbb{R}^2$, one has to understand the behaviour of sequences with unbounded diameter.
\begin{lemma}\label{lem: sup e inf box}
Let $\alpha\in(0,1]$ and $D\subset\R^2$ be a bounded open set containing at least one convex open set of unit area and such that $\operatorname{int}(\overline{D})=D$. Then the problems
\begin{equation}
    \inf \bigg\{ \mathcal{I}^\alpha(\Omega) 
    : \Omega \subseteq D, \, |\Omega| = 1, \, \Omega \text{ convex}, \; \text{open} \bigg\},\quad     \sup \bigg\{ \mathcal{I}^\alpha(\Omega) 
    : \Omega \subseteq D, \, |\Omega| = 1, \, \Omega \text{ convex}, \; \text{open} \bigg\},
\end{equation}
    admit a solution. 
\end{lemma}
\begin{proof}
Let $(\Omega_n)_n$ be a minimizing sequence  formed by  
 open convex domains such that $|\Omega_n|=1$. Up to a subsequence, by the Blaschke Selection Theorem (see \cite[Proposition 2.4.4 and Remark 2.4.2]{BucurButtazzoBook}), there exists a convex compact set $K$ such that $\overline{\Omega_n}$ converges to $K$ with respect to the Hausdorff distance. In particular  $K\subseteq \overline D$ and $|K|=1$. We consider $\Omega:=\operatorname{int}(K)\subset \operatorname{int}(\overline{D})=D$, then it is convex and $|\Omega|=1$ as well. Finally by Lemma \ref{le:I(Omega) continuous wrt Hausdorff}, we conclude. The same holds for a maximizing sequence.
 \end{proof}
 \begin{proof}[Proof of Theorem \ref{thm:box_minimization}]
It is a consequence of Lemma \ref{lem: sup e inf box}.
\end{proof}

For every $\alpha\in(0,1]$, we define
 \[S(\alpha):=\sup \bigg\{ \mathcal{I}^{\alpha}(\Omega)  
    : 
|\Omega| = 1, \, \Omega \text{ convex}, \; \text{open} 
\bigg\}.
\]
Since by Proposition \ref{prop:-1<I<0}, $\mathcal{I}^{\alpha}(\Omega) \leq 0$, we have $S(\alpha) \leq 0$ as well; in particular it is finite. The function $S(\cdot)$ will be used by means of Proposition \ref{prop: lipschitzianita S} to prove Theorem \ref{thm:existence_sup_inf} for any $\alpha\in(0,1]$ and not only $\alpha=1$. Moreover, it will be used to give an equivalent formulation of $\alpha^*$ (see \eqref{eq:definition equivalente alpha*}).

 We show now the local Lipschitz continuity of the function $\alpha\mapsto S(\alpha)$.

\begin{proposition}\label{prop: lipschitzianita S}
We have
$$|\mathcal{I}^{\alpha}(\Omega)-\mathcal{I}^{\beta}(\Omega)|\leq 
\frac{1}{e}|\log(\alpha)-\log(\beta)|
$$
for any $\Omega \subset \R^d$ bounded and convex and any $\alpha, \beta \in (0,1]$, 
together with
$$|S(\alpha)-S(\beta)|\leq 
\frac{1}{e}|\log(\alpha)-\log(\beta)|.
$$
In particular, $S : (0,1]\to \R$ is continuous.
\end{proposition}
\begin{proof}
Let $\Omega$ be convex and open, and $x,y,z \in \overline{\Omega}
$ with $z = \lambda x + (1-\lambda) y$, $\lambda \in [0,1]$. Since $||u||_{L^\infty}=1$, then $u^\alpha-u^\beta$ has constant sign and so it holds
\begin{align*}
|\mathcal{C}_{u_{\Omega}^{\alpha}}(x,y,\lambda) - \mathcal{C}_{u_{\Omega}^{\beta}}(x,y,\lambda)| 
=|\mathcal{C}_{u_{\Omega}^{\alpha}-u_{\Omega}^{\beta}}(x,y,\lambda)| 
\leq  \sup_{t \in [0,1]} |t^{\alpha}-t^{\beta}|=:\omega(\alpha,\beta).
\end{align*}
As a consequence
$$\mathcal{C}_{u_{\Omega}^{\alpha}}(x,y,\lambda) \leq \mathcal{C}_{u_{\Omega}^{\beta}}(x,y,\lambda) +\omega(\alpha,\beta) $$
passing to the infimum over $x,y,\lambda$
$$\mathcal{I}^{\alpha}(\Omega)\leq \mathcal{I}^{\beta}(\Omega) + \omega(\alpha,\beta)$$
and passing to the supremum over $\Omega$
$$S(\alpha)\leq S(\beta) + \omega(\alpha,\beta).$$
Swapping $\alpha$ and $\beta$ we obtain
$$|\mathcal{I}^{\alpha}(\Omega)-\mathcal{I}^{\beta}(\Omega)|\leq \omega(\alpha,\beta), \qquad |S(\alpha)-S(\beta)| \leq \omega(\alpha,\beta).$$
Finally, noticed that $\max_{x\in(0,1]}x|\log x|=\frac{1}{e}$, we get, for $t\neq 0$,
$$
|t^\alpha-t^\beta|
\leq\left|\int_\alpha^\beta t^\theta|\log t|\,d\theta\right|
=\left|\int_\alpha^\beta\frac{t^\theta|\log t^\theta|}{\theta}\,d\theta \right|
\leq\frac1e\left|\int_\alpha^\beta\frac{d\theta}{\theta}\right|
=\frac1e\left|\log\frac{\beta}{\alpha}\right|
$$
and hence the two claims.
\end{proof}

\begin{remark}
\label{rem_gener_sec2_tod}
We point out that all the results in this section can be generalised to any dimension $d\geq 2$, in a verbatim way.
We only explain how to generalise Lemma \ref{lem_no_concav}. Indeed, it is sufficient to apply the planar argument in the two-dimensional section through the contact point $P$, the center of the containing ball and $Q$. Up to a rotation we can work again in the $x$ direction and exploit, at the end, that the sum of the second derivatives except $u_{xx}$ (rather than $u_{yy}$ alone) is nonpositive due to the concavity.
\end{remark}

\section{Non-attainability of the infimum: \texorpdfstring{$\inf \mathcal{I}^\alpha(\Omega)=-1$}{inf I-alpha(Omega) = -1}}
\label{sec_worst_not_exist}
We show first the existence of a sequence of domains $(\Omega_n)_n$ such that $\mathcal{I}^\alpha(\Omega_n)\to -1$.

\begin{lemma}\label{lem:minimizing_sequence_-1}
There exists a sequence of bounded convex planar domains $(\Omega_n)_n$, all with unit area and with diameter tending to \(+\infty\), such that
\[
       \lim_{n\to\infty} \mathcal{I}^\alpha(\Omega_n)=-1\qquad \text{for all }\alpha\in(0,1].
\]
\end{lemma}

\begin{proof}
 We first construct the domains without fixing the area. Since the quantity \(\mathcal{I}^\alpha(\Omega)\) is invariant under homotheties of the domain, the fixed-area normalization will be imposed only at the end.

\textbf{Step 1:} \emph{domain definition}.
For \(n>1\), let
\[
        T_n
        :=
        \left\{
        (x,y)\in\mathbb R^2:
        |x|<n,\quad
        0<y<1-\frac{|x|}{n}
        \right\}.
\]
Thus \(T_n\) is an isosceles triangular domain of height \(1\) and base length \(2n\). It is convex and symmetric with respect to the vertical axis \(x=0\).
Let \(u_n\) be the positive first Dirichlet eigenfunction in \(T_n\), normalized by $ \max_{\overline{T_n}} u_n = 1$.

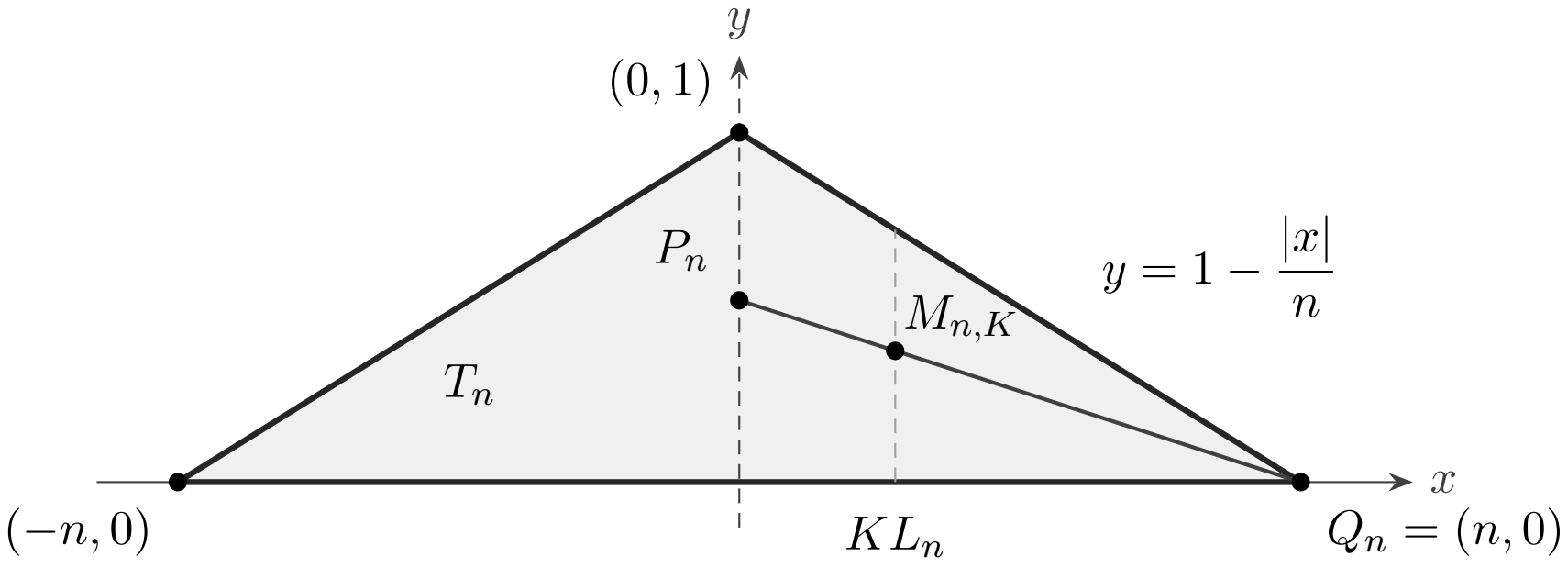
\begin{figure}[htbp]
    \centering
    \begin{tikzpicture}[
        scale=0.9, transform shape,
        x=1cm, y=2.8cm,
        axis/.style={-{Stealth[length=5pt]}, black!75},
        dot/.style={
            circle, fill=black,
            inner sep=0pt, minimum size=4.2pt
        },
        boundary/.style={very thick, black!85},
        auxiliary/.style={densely dashed, gray!75},
    ]

    \def\Nval{4.5}
    \def\KLn{1.25}
    \def\yn{0.52}

    \pgfmathsetmacro{\sigman}{\KLn/\Nval}

    \coordinate (A) at (-\Nval,0);
    \coordinate (B) at (0,1);
    \coordinate (Q) at (\Nval,0);
    \coordinate (P) at (0,\yn);
    \coordinate (M) at
        (\KLn,{(1-\sigman)*\yn});
    \coordinate (H) at
        (\KLn,{1-\sigman});
    \coordinate (F) at (\KLn,0);

    \fill[gray!12] (A) -- (B) -- (Q) -- cycle;

    \draw[axis]
        ({-\Nval-0.65},0) --
        ({\Nval+0.9},0) node[right] {$x$};

    \draw[axis, densely dashed]
        (0,-0.13) -- (0,1.22) node[above] {$y$};

    \draw[boundary, line join=round]
        (A) -- (B) -- (Q) -- cycle;

    \draw[auxiliary] (F) -- (H);

    \draw[black!75, thick] (P) -- (Q);

    \node[dot] at (A) {};
    \node[dot] at (B) {};
    \node[dot] at (Q) {};
    \node[dot
    ] at (P) {};
    \node[dot
    ] at (M) {};

    \node[below left=2pt] at (A) {$(-n,0)$};
    \node[above left=2pt] at (B) {$(0,1)$};

    \node[below right=2pt] at (Q)
        {$Q_n=(n,0)$};

    \node[
    above left=3pt] at (P) {$P_n$};

    \node[
    above right=-2pt] at (M)
        {$M_{n,K}$};

    \node[below=4pt] at (F) {$KL_n$};


    \node at ({-0.48*\Nval},0.28) {$T_n$};

    \path (B) -- (Q)
        node[pos=0.60, above right=2pt]
        {$y=1-\dfrac{|x|}{n}$};

    \end{tikzpicture}

    \caption{The triangular domain $T_n$.}
    \label{fig:TN}
\end{figure}
%
%
%
 
 
 
 
 

\textbf{Step 2:} \emph{upper bound}.
By the log-concavity 
of the first eigenfunction on convex domains and by symmetry, there exists a maximum point $P_n$ such that
\[
        P_n=(0,y_n),
        \qquad
        u_n(P_n)=1.
\]
The height function of \(T_n\) is
\[
        h_n(x)=1-\frac{|x|}{n}, \qquad \max h_n =1.
\]
Let \(L_n\) be the Grieser--Jerison \cite[equation (1.4)]{GrieserJerison98} length scale, namely the length of the longest interval $I_n$ on which
\[
        h_n(x)\ge 1-\frac{1}{L_n^2} \quad \hbox{for $x \in I_n$}.
\]
For the above triangular profile, one has
\begin{equation}\label{eq_stima_LN}
        L_n \leq (2n)^{1/3};
\end{equation}
indeed, the condition above rewrites as $ L_n^2 |x| \leq n$ and since there exists $x\in I_n$ such that $|x| \geq L_n/2$, we have the claim.
%

We now recall the exponential estimate from Grieser--Jerison \cite{GrieserJerison98}. 
By \cite[Lemma~3.2(b)]{GrieserJerison98}, there exists a 
constant $C>0$, uniform in $n$, such that
\begin{equation}\label{eq_stima_maxy}
       \max_y u_n(x,y)
        \le
        C \frac{\psi_n(x)}{ h_n(x)^{1/2}}
        \qquad\text{for all }-n+1 \leq x \leq n-1,
\end{equation}
where the function $\psi_n$ is introduced in \cite[p. 46 and eq. (1.5)]{GrieserJerison98} and it will satisfy \eqref{eq_stima_psiN} below. 
Fix \(K>0\). Then the point \(x=K L_n\) satisfies
\[
        \dist(KL_n,\{-n,n\})\to+\infty,
        \qquad
        h_n(KL_n)=1-\frac{K L_n}{n}\to1,
\]
thus \eqref{eq_stima_maxy} 
applies for \(n\) large and gives 
(up to changing the value of $C$)
\begin{equation}\label{eq_estim_maxy_2}
        \max_y u_n(KL_n,y)
        \le
        C\psi_n(KL_n).
\end{equation}
We also recall by \cite[Definition 3.5]{GrieserJerison98} (see also Definition \ref{def_epsmiddle} below) 
the \(1/3\)-middle is the largest interval \([A_n,B_n]\) such that \[ h_n(x)>1-\frac{3}{L_n^2} \qquad \text{for every } A_n-\frac{L_n}{3}\le x\le B_n+\frac{L_n}{3}. \] Since \(h_n\) is even, 
this interval is centered at \(0\).
%
By \cite[Lemma~3.9]{GrieserJerison98}, since the point of maximum $x_1$ appearing therein \cite[p. 43]{GrieserJerison98} verifies $x_1=0\in [A_n,B_n]$ 
(notice that $\phi$ appearing therein, introduced in \cite[p. 42]{GrieserJerison98}, is nonnegative and even) then, for a uniform constant $C>0$,
\begin{equation}\label{eq_stima_psiN}
        \psi_n(x)
        \le
        C\exp\left(-\frac{|x|}{L_n}\right) 
        \qquad\text{for all }|x|\leq n.
\end{equation}
Combining \eqref{eq_stima_psiN} with \eqref{eq_estim_maxy_2} we obtain (up to changing the value of $C$)
\begin{equation}\label{eq_stima_princip}
        \max_y u_n(KL_n,y)
        \le
        C\psi_n(KL_n)
        \le
        C e^{-K}.
\end{equation}
%
%
%
Let now
\[
        Q_n:=(n,0)\in\partial T_n.
\]
and define
\[
        \sigma_n:=\frac{K L_n}{n},\qquad M_{n,K}:=(1-\sigma_n)P_n+\sigma_n Q_n.
\]
Thus by \eqref{eq_stima_LN} we have \(\sigma_n\to0\) and observed that $u_n(Q_n)=0$, $u_n(P_n)=1$ and $\pr_1(M_{n,K})=K L_n$, by \eqref{eq_stima_princip} we have, for $n$ large, 
%
%
\[
\begin{aligned}
        \mathcal{I}^\alpha(T_n)
        \le
        \mathcal{C}_{u^\alpha_n}(P_n,Q_n,1-\sigma_n)
        =   u^\alpha_n(M_{n,K})-1+\sigma_n   \le   C e^{-\alpha K}-1+\sigma_n.
\end{aligned}
\]
Passing to the upper limit as \(n\to\infty\), and using \(\sigma_n\to0\), we obtain
\[
        \limsup_{n\to\infty} \mathcal{I}^\alpha(T_n)
        \le
        -1+C e^{-\alpha K}.
\]
Since \(K>0\) is arbitrary, letting \(K\to\infty\) gives
\[
        \limsup_{n\to\infty} \mathcal{I}^\alpha(T_n)\le -1.
\]

\textbf{Step 3:} \emph{lower bound}.
Since \(0\le u_n\le1\), for every admissible \(P,Q,\tau\) it holds
\[
\begin{aligned}
        \mathcal{C}_{u^\alpha_n}(P,Q,\tau)
        &=
        u^\alpha_n\bigl(\tau P+(1-\tau)Q\bigr)
        -\tau u_n^{\alpha}(P)
        -(1-\tau)u_n^{\alpha}(Q)
        \\
        &\ge
        -\tau-(1-\tau)
        =
        -1.
\end{aligned}
\]
Hence
\[
        \mathcal{I}^\alpha(T_n)\ge -1.
\]
Combining the two inequalities yields
\[
        \lim_{n\to\infty} \mathcal{I}^\alpha(T_n)=-1.
\]

\textbf{Step 4:} \emph{area normalization}.
By rescaling
\[
        \Omega_n:={\frac{T_n}{\sqrt{|T_n|}}}  = {\frac{T_n}{\sqrt{n}}},
\]
we obtain
\[
        |\Omega_n|=1, \qquad \operatorname{diam}(\Omega_n)
        =
        \frac{ \operatorname{diam}(T_n)}{\sqrt{n}}
        \simeq
        \sqrt{n}
        \longrightarrow+\infty.
\]
Moreover, \(\mathcal{I}^\alpha(\Omega)\) is invariant under homotheties. Therefore
\[
        \lim_{n\to\infty} \mathcal{I}^\alpha(\Omega_n)=\lim_{n\to\infty} \mathcal{I}^\alpha(T_n)=-1.
\]
This concludes the proof.
\end{proof}

Since Lemma \ref{lem:minimizing_sequence_-1} shows the existence of a minimizing sequence $(\Omega_n)_n$ with $\operatorname{diam}(\Omega_n)\to +\infty$, we now prove that the infimum of $\mathcal{I}^\alpha$ is not attained and that every minimizing sequence has 
to satisfy this property. 

\begin{proof}[Proof of Theorem \ref{thm:min not exists}]
    By Proposition \ref{prop:-1<I<0} and Lemma \ref{lem:minimizing_sequence_-1}, the infimum is equal to $-1$ and it is never attained. Let $(\Omega_n)_n$ be a minimizing sequence such that $|\Omega_n|=1$. Up to a translation, we can suppose $0 \in \Omega_n$. Suppose by contradiction that it is uniformly bounded, so there exists a minimum by Lemma \ref{lem: sup e inf box}. This is a contradiction. Then, up to a subsequence, $\operatorname{diam}(\Omega_n)\to+\infty$. Concluding now that the whole sequence diverges is straightforward.

\end{proof}

\section{Attainability of the supremum: \texorpdfstring{$\sup \mathcal{I}^\alpha(\Omega)$}{sup I-alpha(Omega)}} 
\label{sec_best_exist}
This section is devoted to the proof of Theorem \ref{thm:existence_sup_inf}. Observe that for $$\alpha\leq \alpha_{Lind}:=\frac{2+\sqrt{3}}{4},$$then \cite[Theorem 3.9]{Lind94} implies that $\mathcal{I}^\alpha(B_1)=0$. Thus we need to study only the case $\alpha\in[\alpha_{Lind},1]$.

    Let $(\Omega_k)_k$ be a maximizing sequence such that $|\Omega_k|=1$. Suppose that it is uniformly bounded, then a maximizer exists by Lemma \ref{lem: sup e inf box} and we conclude. Assuming, w.l.o.g., $0 \in \Omega_k$, 
    let us now suppose by contradiction that, up to a subsequence, it holds $\operatorname{diam}(\Omega_k)\to+\infty$. Excluding such behaviour will be the hardest part of the proof.    
    
    We rotate each $\Omega_k$ so that the projection onto the $y$-axis has least length. Setting $(a_k, b_k):= \operatorname{pr}_1(\Omega_k)$ and $\Lambda_k:= b_k - a_k $, we have
$$\operatorname{diam}(\Omega_k)\leq \sqrt{2}\Lambda_k.$$
Since $\operatorname{diam}(\Omega_k)$ is diverging, then $\Lambda_k\to+\infty$ as $k\to+\infty.$
For each $x \in [a_k,b_k]
$ we define
$$f_{1,k}(x):= \min\big\{ y \mid (x,y) \in \overline{\Omega_k}\big\}, \qquad f_{2,k}(x):= \max\big\{y \mid (x,y) \in \overline{\Omega_k}\big\}.$$
By convexity of $\Omega_k$, $-f_{1,k}$ and $f_{2,k}$ are concave, and
$$\Omega_k = \Big\{(x,y) \in \R^2 \mid x \in (a_k,b_k), \; y \in \big(f_{1,k}(x), f_{2,k}(x)\big)\Big\}.$$
Since $\operatorname{diam}(\Omega_k)\to+\infty$ and $|\Omega_k|=1$, for $k$ big enough we can suppose that $\min f_{1,k}\geq 0$ and $\max f_{2,k}\leq 1$ up to vertical translation. Then, by rescaling the set, we can suppose that $\min f_{1,k}=0$ and $\max f_{2,k}=1$. In particular, for this rescaled sequence, it still holds that $\Lambda_k$ goes to $+\infty$. We are thus in the setting of \cite{GrieserJerison98} and the results therein apply.

We set
$$h_k:= f_{2,k} - f_{1,k}.$$
Let $L_k$ be the length-scale \cite[pages 43-44]{GrieserJerison98}, i.e. the length of the longest interval $I_k$ such that
$$h_k(x) \geq 1-\frac{1}{L_k^2} \quad \hbox{on $I_k$}.$$

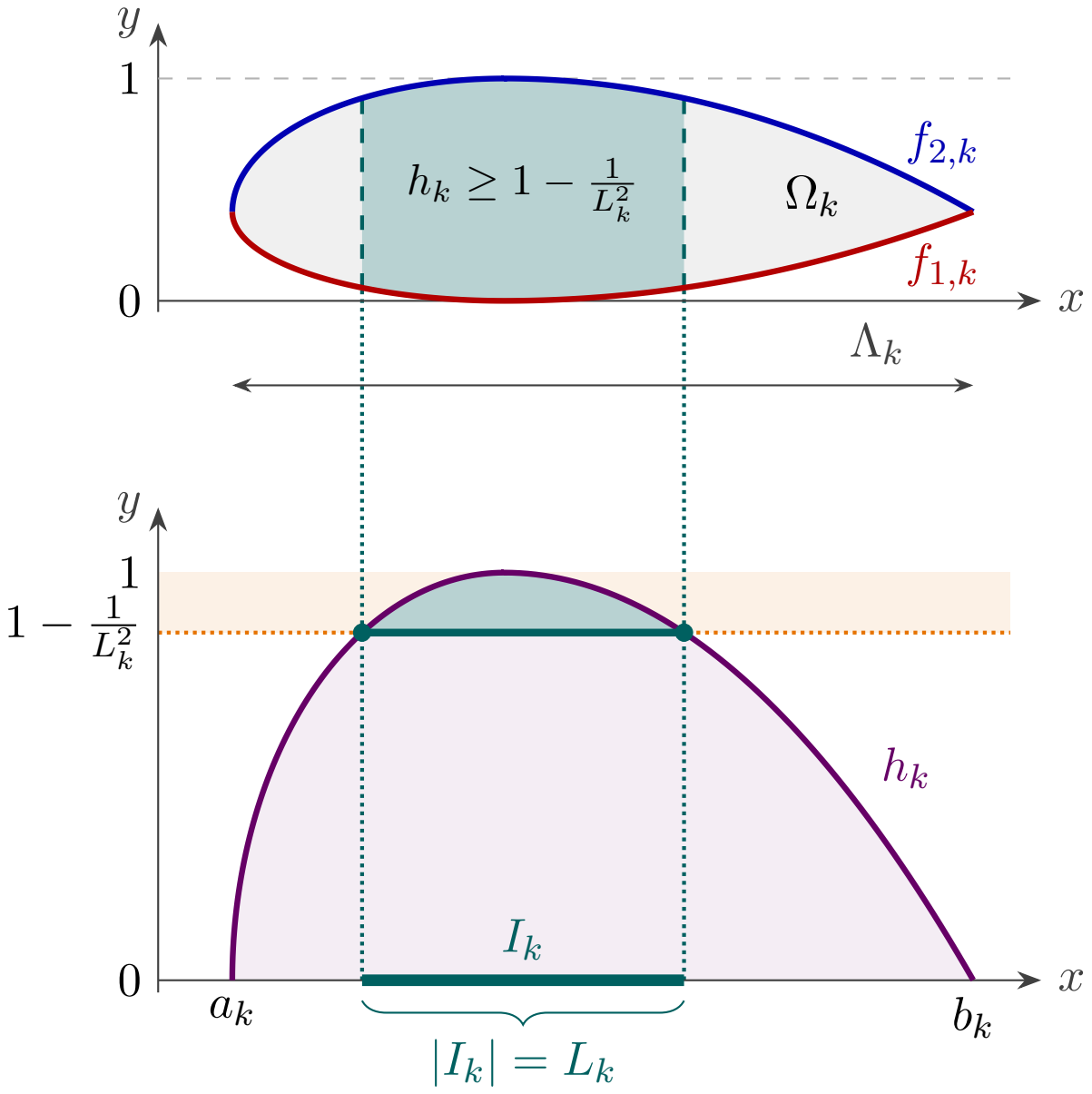
\begin{figure} 
\centering
    \begin{tikzpicture}[scale=0.9, transform shape,x=1cm,declare function={
      hR(\x)  = 1-((\x-\dL)/\dR)^2;          
      f1R(\x) = \thv*(1-hR(\x));
      f2R(\x) = \thv+(1-\thv)*hR(\x);
    },
    axis/.style={-{Stealth[length=5pt]}, black!75},
    dot/.style={circle, fill, inner sep=0pt, minimum size=4.2pt},
    darr/.style={{Stealth[length=4pt]}-{Stealth[length=4pt]}, thick},
    conn/.style={densely dotted, gray!70},
    tag/.style={font=\bfseries\small},
  ]

\begin{scope}[y=3.3cm]
  \begin{pgfonlayer}{bg}
    \fill[cT!10] (-0.6,\tk) rectangle (6.3,1);
    \draw[cT, densely dotted, thick] (-0.6,\tk) -- (6.3,\tk);
    \fill[cH!7]
      plot[domain=0:90, variable=\p, samples=80] ({\dL*(1-cos(\p))},{sin(\p)})
      -- plot[domain=\dL:\bk, samples=60] (\x,{hR(\x)}) -- cycle;
    \fill[cL!28]
      plot[domain=\phia:90, variable=\p, samples=40] ({\dL*(1-cos(\p))},{sin(\p)})
      -- plot[domain=\dL:\Ib, samples=40] (\x,{hR(\x)}) -- cycle;
  \end{pgfonlayer}

  \draw[axis] (-0.6,0) -- (6.55,0) node[right] {$x$};
  \draw[axis] (-0.6,-0.03) -- (-0.6,1.16) node[left] {$y$};
  \node[left] at (-0.6,0) {$0$};
  \node[left] at (-0.6,1) {$1$};
  \node[left] at (-0.6,\tk) {$1-\frac{1}{L_k^{2}}$};

  \draw[cH, very thick]
    plot[domain=0:90, variable=\p, samples=80] ({\dL*(1-cos(\p))},{sin(\p)})
    -- plot[domain=\dL:\bk, samples=60] (\x,{hR(\x)});
  \node[cH, anchor=south west] at (5.12,0.43) {$h_k$};

  \draw[cL, ultra thick] (\Ia,\tk) -- (\Ib,\tk);
  \node[dot, cL] at (\Ia,\tk) {};
  \node[dot, cL] at (\Ib,\tk) {};
  \draw[cL, line width=2.4pt] (\Ia,0) -- (\Ib,0);
  \node[cL, above] at ({(\Ia+\Ib)/2},0.01) {$I_k$};
  \draw[cL, decorate, decoration={brace, mirror, amplitude=5pt}]
    (\Ia,-0.05) -- (\Ib,-0.05)
    node[midway, below=5pt] {$|I_k| = L_k$};
    
  \node[below] at (0,0) {$a_k$};
  \node[below] at (\bk,0) {$b_k$};

  \coordinate (Bak) at (0,0);
  \coordinate (Bbk) at (\bk,0);
  \coordinate (BIa) at (\Ia,0);
  \coordinate (BIb) at (\Ib,0);
  \coordinate (Bxb) at (\xb,{hR(\xb)});
  \coordinate (B1L)  at (-0.6,1);
  \coordinate (BtkL) at (-0.6,\tk);
\end{scope}

\begin{scope}[yshift=5.5cm, y=1.8cm]
  \begin{pgfonlayer}{bg}
    \fill[gray!12]
      plot[domain=0:90, variable=\p, samples=60] ({\dL*(1-cos(\p))},{\thv+(1-\thv)*sin(\p)})
      -- plot[domain=\dL:\bk, samples=60] (\x,{f2R(\x)})
      -- plot[domain=\bk:\dL, samples=60] (\x,{f1R(\x)})
      -- plot[domain=90:0, variable=\p, samples=60] ({\dL*(1-cos(\p))},{\thv*(1-sin(\p))})
      -- cycle;
    \fill[cL!28]
      plot[domain=\phia:90, variable=\p, samples=40] ({\dL*(1-cos(\p))},{\thv+(1-\thv)*sin(\p)})
      -- plot[domain=\dL:\Ib, samples=40] (\x,{f2R(\x)})
      -- plot[domain=\Ib:\dL, samples=40] (\x,{f1R(\x)})
      -- plot[domain=90:\phia, variable=\p, samples=40] ({\dL*(1-cos(\p))},{\thv*(1-sin(\p))})
      -- cycle;
  \end{pgfonlayer}

  \draw[axis] (-0.6,0) -- (6.55,0) node[right] {$x$};
  \draw[axis] (-0.6,-0.05) -- (-0.6,1.25) node[left] {$y$};
  \draw[gray!60, dashed] (-0.6,1) -- (6.3,1);
  \node[left] at (-0.6,0) {$0$};
  \node[left] at (-0.6,1) {$1$};

  \draw[cL, dashed, thick] (\Ia,{\thv*(1-\tk)}) -- (\Ia,{\thv+(1-\thv)*\tk});
  \draw[cL, dashed, thick] (\Ib,{f1R(\Ib)}) -- (\Ib,{f2R(\Ib)});

  \draw[cF2, very thick]
    plot[domain=0:90, variable=\p, samples=60] ({\dL*(1-cos(\p))},{\thv+(1-\thv)*sin(\p)})
    -- plot[domain=\dL:\bk, samples=60] (\x,{f2R(\x)});
  \draw[cF1, very thick]
    plot[domain=0:90, variable=\p, samples=60] ({\dL*(1-cos(\p))},{\thv*(1-sin(\p))})
    -- plot[domain=\dL:\bk, samples=60] (\x,{f1R(\x)});
  \node[cF2] at (5.75,0.70) {$f_{2,k}$};
  \node[cF1] at (5.75,0.15) {$f_{1,k}$};
  \node at (4.7,0.47) {$\Omega_k$};
  \node[font=\small] at ({(\Ia+\Ib)/2},0.5) {$h_k\ge 1-\frac{1}{L_k^{2}}$};

  \coordinate (Aak) at (0,\thv);
  \coordinate (Abk) at (\bk,\thv);
  \coordinate (AIa) at (\Ia,{\thv*(1-\tk)});
  \coordinate (AIb) at (\Ib,{f1R(\Ib)});
  \coordinate (Axb) at (\xb,{f1R(\xb)});
  \coordinate (Lam) at (0,-0.38);
\end{scope}

\draw[darr, black!75, thin] (Lam) -- (Lam -| Bbk)
  node[pos=0.87, above=1pt] {$\Lambda_k$};

\begin{pgfonlayer}{conn}
  \draw[cL, densely dotted, thick] (BIa) -- (AIa);
  \draw[cL, densely dotted, thick] (BIb) -- (AIb);
\end{pgfonlayer}

\end{tikzpicture}
\caption{Graphic representation of $I_k$.}
\end{figure}

\begin{remark}
It holds $$\Lambda_k^{1/3} \leq L_k \leq \Lambda_k$$ thus two possibilities may arise (up to a subsequence): 
\[\frac{L_k}{\Lambda_k} \to 0, \quad \hbox{or}  \quad \frac{L_k}{\Lambda_k} \to \ell \in (0,1].\]
In the first case we may 
argue as in Lemma \ref{lem:minimizing_sequence_-1} and obtain $$\lim_k \mathcal{I}^{\alpha}(\Omega_k) = -1.$$
In particular, $\Omega_k$ cannot be a maximizing sequence. We thus need to discuss the second case. On the other hand, the following computations hold for both cases, without any need of distinguishing. 
\end{remark}

In what follows, we set for the sake of simplicity
$$u_k:=u_{\Omega_k}.$$
\par \textbf{Idea.} We briefly explain the idea of what follows, so that the reader can grasp the underlying structure without the technical details. We want to give an explicit upper bound for $\mathcal{I}^\alpha(\Omega_k)$ as $k\to +\infty$ by choosing suitable points in each $\Omega_k$. Doing so, we end up with two cases (see Figure \ref{fig:epsilon-middle-two-cases}). In the first case, when all the points can be taken inside a good region, we can estimate 
$u_{\Omega_k}$ by the product of two cosines, one along the $x$-axis and one along the $y$-axis. This is reasonable because the sets become very thin, so we expect $u_k$ 
to be controlled, 
at least along the $x$-axis, by 
the one-dimensional eigenfunction, namely a cosine. More precisely, along the $x$-axis $u_k$ 
is bounded by 
the first eigenfunction of a Schr\"odinger operator, as pointed out in \cite{GrieserJerison98}. The other case is easier: some of the points lie outside the good region, so we can show that $u_k$ 
is small there and these points do not contribute much.
\vspace{5pt}

Let $\phi_k$ be the first positive eigenfunction of the operator
$$-\frac{d^2}{dx^2} + \frac{\pi^2}{h_k(x)^2} \qquad \hbox{on $(a_k,b_k)$}$$
with Dirichlet boundary conditions, and normalized $\norm{\phi_k}_{\infty}=1$. We fix
$$x_k \in \operatorname{argmax} \phi_k.$$

We have the following consequence of the Andrews-Clutterbuck improved log-concavity \cite{AndrewsClutterbuck}.
 
\begin{lemma}\label{lem:stima phi con coseno}
We have
$$\phi_k(x) \leq \cos^4\left(\frac{\pi|x-x_k|}{2\Lambda_k}\right) \qquad \hbox{for $x \in [a_k,b_k]$}.$$
\end{lemma}

\begin{proof}
Let 
$$W_k(x):= \frac{\pi^2}{h_k(x)^2}.$$
We have that $W_k$ is convex in $(a_k,b_k)$, since $h_k$ is concave and positive in $(a_k,b_k)$, thus it is $-2$-concave. We suppose first that 
$h_k$ is positive on $[a_k,b_k]$. Then $W_k$ is convex in $[a_k,b_k]$. By \cite[Theorem 1.5 and page 902]{AndrewsClutterbuck}, set
$$v_k:= \log(\phi_k)$$
we have
$$\big(v_k'(x')-v_k'(x)\big) \operatorname{sgn}(x'-x) \leq - \frac{2\pi}{\Lambda_k} \tan\left(\frac{\pi |x'-x|}{2 \Lambda_k}\right).$$
Let $x>x'=x_k$. Then $\phi'_k(x_k)=0$, $v_k'(x_k) = 0$ and hence 
$$v_k'(x) \leq - \frac{2\pi}{\Lambda_k} \tan\left(\frac{\pi (x-x_k)}{2 \Lambda_k}\right);$$
integrating and exploiting $\phi_k(x_k)=1$, 
\begin{align*}
v_k(x) &\leq v_k(x_k) - \frac{2\pi}{\Lambda_k} \int_{x_k}^x\tan\left(\frac{\pi (t-x_k)}{2 \Lambda_k}\right)dt \\
& = 4 \log\left(\cos\left(\frac{\pi(x-x_k)}{2 \Lambda_k}\right)\right) =\log\left(\cos^4\left(\frac{\pi(x-x_k)}{2 \Lambda_k}\right)\right)
\end{align*}
and hence similarly we argue for $x<x_k$.  Moreover, the inequality trivially holds when $x\in\{a_k,b_k\}$. The general case follows by an approximation argument.
Set $ I_\varepsilon:=[a_k+\varepsilon,b_k-\varepsilon]$ and $I:=[a_k,b_k]$, let $\mu$ and $\mu_\varepsilon$ denote the first Dirichlet eigenvalues of $-\frac{d^2}{dx^2}+W_k$ on $I$ and $I_\varepsilon$, respectively, and let $\phi$ and $\phi_\varepsilon$ be the corresponding
positive eigenfunctions, normalized in $L^\infty$, and extend to zero $\phi_{\eps}$ on $I\setminus I_{\eps}$. 
We first establish the convergence of the eigenvalues. By monotonicity $\mu\leq \mu_\eps$. Defining $d(x):=\operatorname{dist}(x,\partial I)$, by concavity and
nonnegativity of $h_k$, it holds $h_k(x)\ge c_k\,d(x)$ and so
\[ 0\le W_k(x)\le \frac{C_k}{d(x)^2}.\]
Therefore, Hardy's inequality gives
\[ \int_I W_kv^2\,dx \le C_k\int_I\frac{v^2}{d(x)^2}\,dx \le 4C_k\int_I|v'|^2\,dx \qquad\text{for all }v\in H^1_0(I), \]
implying the continuity of this integral as $v'$ converges in $L^2(I)$.
Choose a sequence $\psi_n\in C_c^\infty(I)$ converging to $\phi$ strongly in $H^1_0(I)$. For any fixed $n$, there exists an $\eps$ small enough such that $\psi_n\in H^1_0(I_\eps)$ and so
\[
\mu_\eps\leq\frac{\int_I\bigl(|\psi_n'|^2+W_k \psi_n^2\bigr)\,dx}{\|\psi_n\|_{L^2(I)}^2}
\]
thus
\[
\limsup_{\eps \to 0}\mu_\eps\leq\frac{\int_I\bigl(|\psi_n'|^2+W_k \psi_n^2\bigr)\,dx}{\|\psi_n\|_{L^2(I)}^2}
\longrightarrow
\frac{\int_I\bigl(|\phi'|^2+W_k\phi^2\bigr)\,dx}{\|\phi\|_{L^2(I)}^2}
=\mu.
\]
Let us now show that $\phi_\eps$ uniformly converge to $\phi$. Testing with $\phi_\varepsilon$ and by nonnegativity of $W_k$, we obtain
\[
\int_I|\phi_\varepsilon'|^2\, dx\leq\int_I\bigl(|\phi_\varepsilon'|^2
          +W_k\phi_\varepsilon^2\bigr)\,dx
=\mu_\varepsilon\int_I\phi_\varepsilon^2\,dx
\le C|I|,
\]
and therefore $\phi_\varepsilon$ are uniformly bounded in $H^1_0(I)$.
Up to a subsequence, there exists $\tilde{\phi}\in H^1_0(I)$ such that
\[
\phi_{\eps}\rightharpoonup \tilde{\phi}
\quad\text{weakly in }H^1_0(I),
\qquad
\phi_{\eps}\longrightarrow \tilde{\phi}
\quad\text{strongly in }L^2(I).
\]
Furthermore, for every $x,y\in\overline I$,
\[
|\phi_{\eps}(x)-\phi_{\eps}(y)|
\le
\|\phi_{\eps}'\|_{L^2(I)}\,|x-y|^{1/2}
\le C|x-y|^{1/2}.
\]
Ascoli--Arzelà theorem therefore yields, up to a subsequence, uniform convergence on $\overline I$. In particular $\tilde{\phi}\ge0$ and $\|\tilde{\phi}\|_{L^\infty(I)}=1$. By weak lower semicontinuity and Fatou's lemma,
\begin{align*}
\int_I\bigl(|\tilde{\phi}'|^2+W_k \tilde{\phi}^2\bigr)\,dx\le \liminf_{\eps \to 0
}\int_I\bigl(|\phi_\eps'|^2+W_k\phi_\eps^2\bigr)\,dx=\lim_{\eps\to0
}
  \mu_{\eps}\|\phi_{\eps}\|_{L^2(I)}^2
=\mu\|\tilde{\phi}\|_{L^2(I)}^2.
\end{align*}
The reverse inequality follows from the variational characterization
of $\mu$. Hence $\tilde{\phi}=\phi$, 
so that $\phi_{\varepsilon}
\to\phi=\phi_k$ uniformly on $\overline I$.

Let $x_\varepsilon$ be a maximum point of $\phi_\varepsilon$. Since $W_k$ is convex and bounded on $I_\varepsilon$, the first part of the proof applies on $I_\varepsilon$, whose length is $\Lambda_k-2\varepsilon$, and we get
\[
\phi_\varepsilon(x)\le\cos^4\Big(\frac{\pi|x-x_\varepsilon|}{2(\Lambda_k-2\eps)}\Big)\qquad\text{for every }x\in\overline{I_\eps}.
\]
Up to a further subsequence, $x_{\varepsilon}
\to\bar x\in\overline I$, and by uniform convergence $\phi_k(\bar x)=\lim_{\eps}
\phi_{\varepsilon}
(x_{\varepsilon}
)=1$. Passing to the limit in the previous inequality, we obtain
\[
\phi_k(x)\le\cos^4\Big(\frac{\pi|x-\bar x|}{2\Lambda_k}\Big)\qquad\text{for every }x\in I.
\]
Moreover the inequality is trivial for $x\in\{a_k,b_k\}$, where $\phi_k$ vanishes. Since the right-hand side is smaller than $1$ for $x\neq\bar x$, $\bar x$ is the unique maximum point of $\phi_k$, that is $\bar x=x_k$, and the claim follows.
\end{proof}

\begin{remark}
    We highlight that the conclusion of Lemma \ref{lem:stima phi con coseno} holds in more general settings independent of the framework of the present paper, namely for $\phi$ solution of
    $$-\phi'' + W(x) \phi = \mu_1 \phi \quad \hbox{in $I=(a,b)$}, \qquad \phi=0 \quad \hbox{on $\partial I$}, \qquad \norm{\phi}_{\infty}=1,$$
    with $W$ convex in $(a,b)$ (not necessarily bounded) and $0\leq W(x)\leq \frac{C}{\dist^2(x,\partial I)}$ for some $C>0$. 
\end{remark}

We recall now the following facts from \cite{GrieserJerison98}.
\begin{definition}(\cite[Definition 3.5]{GrieserJerison98})
\label{def_epsmiddle}
For all $\eps \in \big(0,\frac{1}{3}\big)$, the $\eps$-middle is the largest interval $I_k^{\eps}=[A_k^{\eps}, B_k^{\eps}]$ where
    \[h_k(x) >
    1- \frac{1}{\eps L_k^2} \qquad \hbox{on $[A_k^{\eps}-\eps L_k, B_k^{\eps}+\eps L_k]$}.\]
    Observe that a monotonicity in $\eps$ holds, i.e. $\eps < \eps' \implies I_k^{\eps'}\subset I_k^{\eps}$. Moreover we define
    \[\Omega_k^{\eps}:=\left\{(x,y) \in \Omega_k \mid x \in I_k^{\eps}\right\}.\]
\end{definition}
We now recall some properties from \cite{GrieserJerison98}.
\begin{proposition}\label{prop: stime phi e u con delta}
    For any $\delta >0$ there exists $\eps=\eps_{\delta} \in (0,\frac{1}{3})$, not depending on $k$, such that 
\[\phi_k(x) \geq \delta \implies x \in I_k^{\eps}\]
    and moreover
    \[x \notin I_k^{\eps} \implies u_k(x,y) <\delta.\]
\end{proposition}
\begin{proof}
    See \cite[Lemma 3.17]{GrieserJerison98}.
\end{proof}

\begin{proposition}\label{prop: sviluppo h e f} The following inequalities hold
\[ h_k(x) = 1 + O_{\eps}(L_k^{-2}), \qquad |I_k^{\eps}|\leq C_{\eps}L_k, \qquad |f'_{1,k}|+|f'_{2,k}|=|h'_k| \leq C_{\eps} L_k^{-3} \;\;\text{a.e. on $I_k^{\eps}$}. \]
In particular
\begin{equation}\label{eq:stima_pazza_1}
        f_{i,k}(x) = f_{i,k}(x') + O_{\eps}(L_k^{-2})\qquad \hbox{for $x,x' \in I_k^{\eps}$}.
\end{equation}
\end{proposition}
\begin{proof}
    These are a consequence of $h_k(x)\leq 1$ and \cite[Equations (3.7), (3.8) and Lemma 3.1]{GrieserJerison98}. Thus \[|f_{i,k}(x)-f_{i,k}(x')|\leq C_{\eps} L_k^{-2} \qquad \hbox{for $x,x' \in I_k^{\eps}$},\]
    and so \eqref{eq:stima_pazza_1} holds.
\end{proof}

\textbf{Notation.} We define 
    \[V_k(x,y) :=\phi_k(x) \sin \big(\beta_k(x,y)\big), \qquad \beta_k(x,y):= \pi \frac{y-f_{1,k}(x)}{h_k(x)}.\]
Notice that $\beta_k(\overline{\Omega_k^{\eps}})=[0,\pi]$.
We also define, for $(x,t) \in I_k^{\eps} \times [0,1]$, 
    \[T_k(x,t):=\big(x, (1-t) f_{1,k}(x) + t f_{2,k}(x)\big) = \big(x, f_{1,k}(x)+th_k(x)\big),\]
so that $\beta_k(T_k(x,t))=\pi t$, and 
    \[U_k(x,t) := V_k(T_k(x,t)) = \phi_k(x) \sin(\pi t).\]

\begin{lemma}\label{lem:stima_pazza_2} 
It holds
  \[      \left|u_k(x,y) - V_k(x,y)\right| \leq \frac{C_{\eps}}{L_k} \quad \hbox{for $(x,y) \in \overline{\Omega_k^{\eps}}$}.
  \]
\end{lemma}
\begin{proof}
See \cite[Theorem 1.6]{GrieserJerison98}: as remarked after, the estimate holds on $I_k^\eps$ with a constant depending only on $\eps$ by \cite[Lemma 3.16]{GrieserJerison98}. 
Notice that the inequality actually holds up to the boundary, by continuity.
\end{proof}

\begin{proof}[Conclusion of the Proof of Theorem \ref{thm:existence_sup_inf}]
Adopting the notation of this Section, for any $P,Q \in \overline{\Omega_k^{\eps}}$ and $\lambda \in [0,1]$ we have
$$\mathcal{C}_{u_k}(P,Q,\lambda) \leq \mathcal{C}_{V_k}(P,Q,\lambda) + \frac{2C_{\eps}}{L_k}.$$
We choose 
\[P = T_k(x,t), \quad Q = T_k(x',t'), \quad Z := \lambda P + (1-\lambda) Q\]
with $x, x' \in I_k^{\eps}$ and $t,t' \in [0,1]$. Observe that by convexity $Z \in \overline{\Omega_k^{\eps}}$. Then, it holds by \eqref{eq:stima_pazza_1}, 
\begin{align*}
    \operatorname{pr}_2(Z) & = \lambda f_{1,k}(x) + (1-\lambda) f_{1,k}(x') + \lambda t h_k(x) + (1-\lambda) t' h_k(x') \\
    & = f_{1,k}(z) + \lambda t + (1-\lambda) t' + O_{\eps}(L_k^{-2}) \\
    & = f_{1,k}(z) + \tau + O_{\eps}(L_k^{-2})
\end{align*}
where $ z:=\operatorname{pr}_1(Z) = \lambda x + (1-\lambda)x' \in I_k^{\eps}$ and $\tau:=\lambda t + (1-\lambda) t'$.
Thus by Proposition \ref{prop: sviluppo h e f} 
$$\beta_k(Z) = \pi \frac{\tau + O_{\eps}(L_k^{-2})}{h_k(z)} = \pi \frac{\tau + O_{\eps}(L_k^{-2}) }{1+ O_{\eps}(L_k^{-2})},$$
and so
$$\sin(\beta_k(Z)) = \sin(\pi \tau) +  O_{\eps}(L_k^{-2}).$$
Recalling that $|\phi_k|\leq 1$, we obtain
$$V_k(Z) = \phi_k(z)\sin(\pi \tau) +  O_{\eps}(L_k^{-2}) = U_k(z,\tau) +  O_{\eps}(L_k^{-2}). $$
Since 
\begin{equation}\label{eq: stima per usare alpha}
|a^s-b^s|\leq |a-b|^s,\quad \forall a,b\geq 0, \; \forall s\in(0,1],
\end{equation}
then
\[
\mathcal{C}_{u^\alpha_k}(P,Q,\lambda) \leq V^\alpha_k(Z) - \lambda U^\alpha_k(x,t) - (1-\lambda) U^\alpha_k(x',t') + \frac{2C^\alpha_{\eps}}{L^\alpha_k}\leq  \mathcal{C}_{U^\alpha_k}\big((x,t), (x',t'),\lambda\big)+\frac{3C^\alpha_{\eps}}{L^\alpha_k}.
\]
In particular
$$\mathcal{I}^\alpha(\Omega_k) \leq \inf_{\overline{\Omega_k^{\eps}} \times \overline{\Omega_k^{\eps}} \times [0,1]} \mathcal{C}_{u^\alpha_k} \leq \mathcal{C}_{U^\alpha_k}\big((x,t), (x',t'), \lambda\big)+\frac{3C^\alpha_{\eps}}{L^\alpha_k}.$$
Now, to gain a large negative number on the r.h.s., we would like
$$U_k(x,t) = 1.$$ 
To do so, we should choose  
\[(x,t) = \left(x_k, \frac{1}{2}\right), \qquad (x',t') = (x',0),\]
but to do so, we need to ensure $x_k \in I_k^{\eps}$. This can be done by exploiting Proposition \ref{prop: stime phi e u con delta} with $\tilde\delta=1/2$ (or a whatever number in $(0,1]$) and $\eps\leq \eps_{\tilde \delta}$ (recall indeed that $\phi_k(x_k)=1$). Exploiting $U_k(x',t')\geq 0$ we obtain
\begin{equation}\label{eq_IalphaOmegak}
\begin{aligned}
    \mathcal{I}^\alpha(\Omega_k) &\leq U^\alpha_k\left(\lambda x_k + (1-\lambda)x', \frac{\lambda}{2} + (1-\lambda)t'\right) - \lambda +\frac{3C^\alpha_{\eps}}{L^\alpha_k} \\
    &= \phi^\alpha_k\big(\lambda x_k + (1-\lambda)x'\big) \sin^\alpha\left(\pi \left(\frac{\lambda}{2} + (1-\lambda)t'\right)\right)- \lambda +\frac{3C^\alpha_{\eps}}{L^\alpha_k}.
\end{aligned}
\end{equation}
Then 
with no loss of generality, for a fixed $k$ we assume
$$D_k:=b_k-x_k\geq \frac{\Lambda_k}{2}$$
and 
for $\gamma\in (0,1)$ (which will be fixed later), we choose $x'$ such that \[ x'=x_k+\gamma D_k = (1-\gamma)x_k + \gamma b_k,\]
so that $x' \in (x_k, b_k) \subset (a_k,b_k)$. Such a choice of $x'$ will be useful in what follows since $|x_k-x'| 
\sim \Lambda_k$ 
(see \eqref{eq:stima I con coseno} below). We will need to split two cases:
\begin{enumerate}
    \item $x'\in I^\eps_k$: we will exploit the upper bound on $\phi_k$ given by improved log-concavity provided in Lemma \ref{lem:stima phi con coseno};
    \item $x'\not\in I^\eps_k$: we will exploit the localization of nullity $u_k <\delta$ given by Proposition \ref{prop: stime phi e u con delta}.
\end{enumerate}

\begin{figure}[htbp]
\centering
\begin{tikzpicture}[
  x=0.77cm,y=0.95cm,
  >=Latex,
  every node/.style={font=\scriptsize},
  domainshape/.style={draw=black,thick,fill=gray!5},
  guide/.style={densely dashed,draw=gray!70},
  chord/.style={thick},
  middlerange/.style={black,line width=1.3pt},
  pointmark/.style={circle,fill=black,inner sep=1.35pt}
]
\begin{scope}[x=0.9cm, y=1.62cm, declare function={
    hR(\x)  = 1-((\x-\dL)/\dR)^2;
    f1R(\x) = \thv*(1-hR(\x));
    f2R(\x) = \thv+(1-\thv)*hR(\x);}]
\pgfmathsetmacro{\xp}{\dL+0.7*(\bk-\dL)}
\def\domain{plot[domain=0:90, variable=\p, samples=60]
    ({\dL*(1-cos(\p))},{\thv+(1-\thv)*sin(\p)})
  -- plot[domain=\dL:\bk, samples=60] (\x,{f2R(\x)})
  -- plot[domain=\bk:\dL, samples=60] (\x,{f1R(\x)})
  -- plot[domain=90:0, variable=\p, samples=60]
    ({\dL*(1-cos(\p))},{\thv*(1-sin(\p))}) -- cycle}

\begin{scope}
  \node[font=\small] at (3.10,1.45)
    {\textbf{Case (1)}: $x'\in I_k^{\varepsilon}$};

  \path[domainshape] \domain;
  \begin{scope}
    \clip \domain;
    \fill[gray!22] (0.51,-0.1) rectangle (5.17,1.1);
  \end{scope}
  \draw[thick] \domain;

  \node at (1.15,0.47) {$\Omega_k^{\varepsilon}$};

  \coordinate (Pone) at (\dL,0.5);
  \coordinate (Qone) at (\xp,{f1R(\xp)});
  \coordinate (Zone) at ($(Pone)!0.42!(Qone)$);

  \draw[guide] (\dL,0)--(\dL,1);
  \draw[chord] (Pone)--(Qone);
  \draw[guide] (\dL,-0.03)--(\dL,-0.4);
  \draw[guide] (Zone)--($(Zone |- 0,-0.4)$);
  \draw[guide] (Qone)--($(Qone |- 0,-0.4)$);

  \node[pointmark,label=above left:$P$] at (Pone) {};
  \node[pointmark,label=above right:$Z$] at (Zone) {};
  \node[pointmark,label=below right:$Q$] at (Qone) {};

  \draw[->] (-0.2,-0.4)--(6.4,-0.4) node[right] {$x$};
  \node[below] at (\dL,-0.4) {$x_k$};
  \node[below] at ($(Zone |- 0,-0.4)$) {$z$};
  \node[below] at (\xp,-0.4) {$x'$};

  \draw[middlerange] (0.51,-0.74)--(5.17,-0.74);
  \draw (0.51,-0.785)--(0.51,-0.695)
        (5.17,-0.785)--(5.17,-0.695);
  \node[below] at (2.84,-0.76) {$I_k^{\varepsilon}$};
\end{scope}

\begin{scope}[xshift=6.50cm]
  \node[font=\small] at (3.10,1.45)
    {\textbf{Case (2)}: $x'\notin I_k^{\varepsilon}$};

  \path[domainshape] \domain;
  \begin{scope}
    \clip \domain;
    \fill[gray!22] (0.51,-0.1) rectangle (4.25,1.1);
  \end{scope}
  \draw[thick] \domain;

  \node at (1.15,0.47) {$\Omega_k^{\varepsilon}$};

  \coordinate (Ptwo) at (\dL,0.5);
  \coordinate (Qtwo) at (\bk,\thv);
  \coordinate (Ztwo) at ($(Ptwo)!0.7!(Qtwo)$);

  \draw[guide] (\dL,0)--(\dL,1);
  \draw[chord] (Ptwo)--(Qtwo);
  \draw[guide] (\dL,-0.03)--(\dL,-0.4);
  \draw[guide] (Ztwo)--($(Ztwo |- 0,-0.4)$);
  \draw[guide] (\bk,0.34)--(\bk,-0.4);

  \node[pointmark,label=above:$P$] at (Ptwo) {};
  \node[pointmark] at (Ztwo) {};
  \node at ($(Ztwo)+(-0.24,0.17)$) {$Z$};
  \node[pointmark,label=above right:$Q$] at (Qtwo) {};

  \draw[->] (-0.2,-0.4)--(6.4,-0.4) node[right] {$x$};
  \node[below] at (\dL,-0.4) {$x_k$};
  \node[below] at ($(Ztwo |- 0,-0.4)$) {$x'$};
  \node[below] at (\bk,-0.4) {$b_k$};

  \draw[middlerange] (0.51,-0.74)--(4.25,-0.74);
  \draw (0.51,-0.785)--(0.51,-0.695)
        (4.25,-0.785)--(4.25,-0.695);
  \node[below] at (2.38,-0.76) {$I_k^{\varepsilon}$};
\end{scope}
\end{scope}
\end{tikzpicture}
\caption{Geometric configurations in Cases~(1) and~(2).}
\label{fig:epsilon-middle-two-cases}
\end{figure}
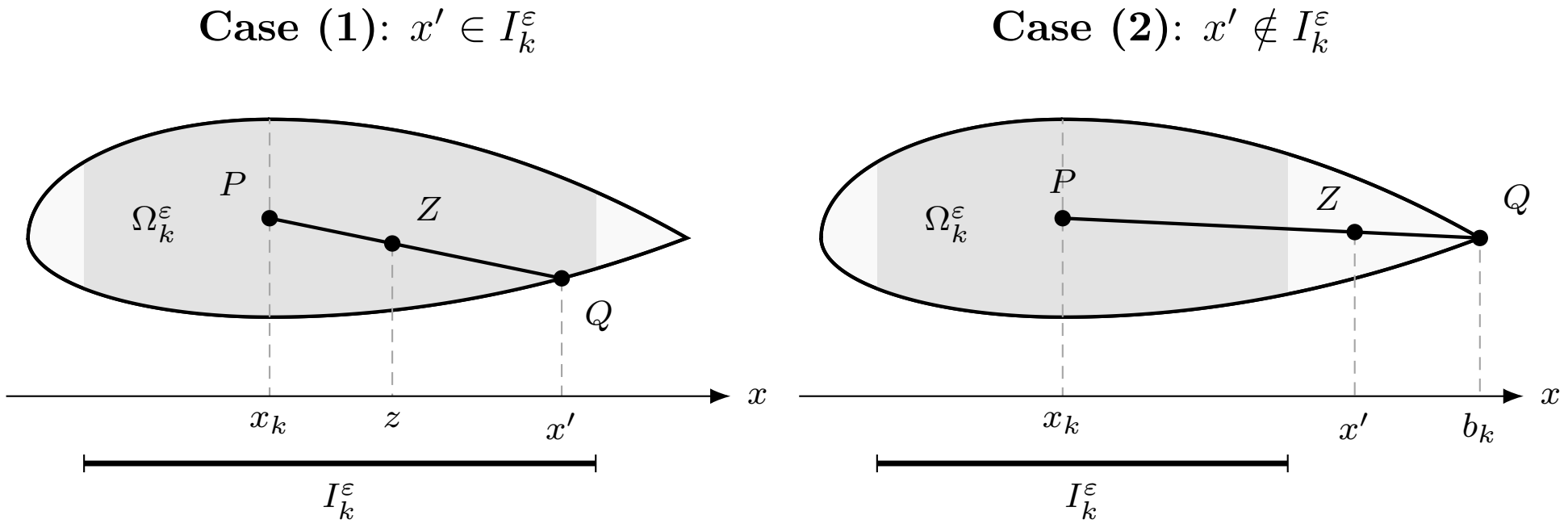
%
%
\emph{Case (1).} If $x'\in I^\eps_k$, then by \eqref{eq_IalphaOmegak} and Lemma \ref{lem:stima phi con coseno}, being cosine positive and nonincreasing in $(0,\frac{\pi}{2})$, we obtain
\begin{equation}\label{eq:stima I con coseno}
\begin{aligned}
    \mathcal{I}^\alpha(\Omega_k) & \leq \cos^{4\alpha}\left(\frac{\pi(1-\lambda)|x_k -x'|}{2\Lambda_k}\right) \sin^\alpha\left(\frac{\pi \lambda}{2}\right)- \lambda +\frac{3C^\alpha_{\eps}}{L^\alpha_k} \\
    & = \cos^{4\alpha}\left(\frac{\pi(1-\lambda)\gamma D_k}{2\Lambda_k}\right) \sin^\alpha\left(\frac{\pi \lambda}{2}\right)- \lambda +\frac{3C^\alpha_{\eps}}{L^\alpha_k} \\
    & \leq \cos^{4\alpha}\left(\frac{\pi\theta\gamma}{4}\right) \cos^\alpha\left(\frac{\pi \theta}{2}\right)+\theta-1 +\frac{3C^\alpha_{\eps}}{L^\alpha_k}, 
\end{aligned}
\end{equation}
where $\theta := 1-\lambda$.

\emph{Case (2).} Assume now $x'\not\in I^\eps_k$. We estimate
$$\mathcal{C}_{u^\alpha_k}(P,Q,\lambda) = u^\alpha_k\big(\lambda P + (1-\lambda)Q\big) - \lambda u^\alpha_k(P) - (1-\lambda) u^\alpha_k(Q)$$
for a new suitable choice of $Q$. Indeed let $Q$ such that $\operatorname{pr}_1(Q)=b_k$, then by choosing $\lambda:=1-\gamma$ we obtain
\[\operatorname{pr}_1\big(\lambda P + (1-\lambda) Q\big) = \lambda x_k + (1-\lambda) b_k=x'.\]
Since $x'\not \in I^\eps_k$, by Proposition \ref{prop: stime phi e u con delta}, for any $\delta \in (0,1)$ and for all $\eps\leq \eps_\delta$ we get
\[u_k^\alpha\big(\lambda P + (1-\lambda) Q\big) <\delta^\alpha.\]
We may assume to have fixed the smallest $\eps$ among this and the previously fixed $\eps$ before, thanks to the monotonicity of the intervals $I_k^{\eps}$.
Then by Lemma \ref{lem:stima_pazza_2},
\begin{equation} \label{eq_casox'notin}
    \mathcal{C}_{u_k^\alpha}(P,Q,\lambda) \leq  u^\alpha_k\big(\lambda P + (1-\lambda)Q\big) - \lambda +O(L^{-1}_k)\leq \delta^\alpha+\gamma-1 +O(L^{-1}_k).
\end{equation}
Joining the two relations \eqref{eq:stima I con coseno} and \eqref{eq_casox'notin}, then for any $\gamma,\delta,\theta\in(0,1)$ and $\eps\leq\min\{\eps_{\delta},\eps_{\tilde\delta}\}$ it holds 
\[  \mathcal{I}^\alpha(\Omega_k) \leq \max\Bigg\{ \cos^{4\alpha}\left(\frac{\pi\theta\gamma}{4}\right) \cos^\alpha\left(\frac{\pi \theta}{2}\right)- 1+\theta +\frac{3C^\alpha_{\eps}}{L^\alpha_k},  \delta^\alpha+\gamma-1 +O(L^{-1}_k) \Bigg\} \quad \forall k\in \mathbb{N}.\]
Choosing a sufficiently small $\eps$ (independent of $k$), and sending $k\to +\infty$ first and $\delta \to 0$ then, 
we have 
\begin{equation}\label{eq:stima finale limsup}
    \limsup_k \mathcal{I}^\alpha(\Omega_k) \leq \inf_{\gamma \in (0,1)}\max\left\{ \gamma , \inf_{\theta \in (0,1)}\left(\cos^{4\alpha}\left(\frac{\pi\theta\gamma}{4}\right) \cos^\alpha\left(\frac{\pi \theta}{2}\right)+ \theta\right)\right\} - 1.
\end{equation}
To get a concrete estimate we evaluate the infimum at $\gamma = \frac{8}{9}$, $\theta = \frac{3}{4}$, and recalling that $\alpha\in[\alpha_{Lind},1]$ it holds
\begin{align}\label{eq:approsimazione stime limsup}
     \max \left\{ \frac{8}{9}, \,q^\alpha + \frac{3}{4} \right\} - 1 
    &
    = q^\alpha - \frac{1}{4}, \qquad \text{where } q:= \cos^{4} \bigg( \frac{\pi}{6} \bigg) \cos \bigg( \frac{3}{8}\pi\bigg).
\end{align}
Finally let us prove the positivity of the function $F:[\alpha_{Lind},1]\to \R$ defined as 
\[F(s):=\frac{1}{4}-q^s-\frac{s-\alpha_{Lind}}{e\alpha_{Lind}}. \]
 Since it is smooth and $F''(s)=-\log^2(q)q^s<0$, then the minimum is attained at $s=\alpha_{Lind}$ or $s=1$ where $F(\alpha_{Lind})>0$ and $F(1)>0$. Thus recalling that $S(\alpha_{Lind})=0$ and by \eqref{eq:stima finale limsup}, \eqref{eq:approsimazione stime limsup} and Proposition \ref{prop: lipschitzianita S}, it holds (exploiting $\log(x)\leq x-1$)
\[ S(\alpha)=\limsup_k \mathcal{I}^\alpha(\Omega_k) < -\frac{\alpha-\alpha_{Lind}}{e\alpha_{Lind}}\leq-\frac1e\log\frac{\alpha}{\alpha_{Lind}}\leq S(\alpha)\]
and this is a contradiction. Thus Theorem \ref{thm:existence_sup_inf} holds.
\end{proof}


\subsection{Precompactness threshold}
\label{sec_precompact}

We observe that the previous proof of Theorem \ref{thm:existence_sup_inf} works also for values of $\alpha$ which are slightly smaller than $\alpha_{Ball}$: indeed, $\alpha_{Lind}$ itself is smaller, but more in general it is sufficient to pursue a finer analysis of \eqref{eq:stima finale limsup} to find even smaller values of $\alpha$. From this fact and the proof itself, we observe that there exists some $\bar{\alpha}<\alpha_{Ball}$ such that, for any $\alpha>\bar{\alpha}$, the maximizing sequences for $\sup \mathcal{I}^{\alpha}$ are precompact (up to translation and renormalization) in the class of nondegenerate domains. This fact is not obvious a priori since, for any $\alpha \leq \frac{1}{2}$, the property is false, being squeezing rectangles a counterexample (we recall, indeed, that the first eigenfunction is $\frac{1}{2}$-concave over rectangles). 
In what follows, we show the proof of Theorem \ref{thm_precompact_threshold}, proving that $\alpha=\frac{1}{2}$ is the actual threshold for precompactness.


\begin{proof}[Proof of Theorem \ref{thm_precompact_threshold}]
We show first the following fact: there exists $C_\alpha>0$ such that, for every sequence $(\Omega_k)_k$ of bounded open convex planar domains whose closures, after diameter normalization and translations, converge in the Hausdorff metric to a segment,
\begin{equation}\label{gmadd:thinbound}
 \limsup_{k\to\infty}\mathcal I^\alpha(\Omega_k)\leq-C_\alpha.
\end{equation}
Up to suitable transformations, 
we work in the setting of Section \ref{sec_best_exist}: 
\[
 \operatorname{diam}(\Omega_k)\leq\sqrt2\,\Lambda_k,
 \qquad \Lambda_k^{1/3}\leq L_k\leq\Lambda_k,
\]
so $L_k\to\infty$. 
Fix $\lambda\in(0,1)$. 
By continuity (recall that $\phi_k(x_k)=1$), there exists
$x_k'\in(x_k,b_k)$ such that $\phi_k(x_k')=\lambda$.
Fix now $\varepsilon=\varepsilon_\lambda>0$ as in
Proposition~\ref{prop: stime phi e u con delta},
with $\delta=\lambda$. Since
$\phi_k(x_k)=1\geq\lambda$ and $\phi_k(x_k')=\lambda$,
both $x_k$ and $x_k'$ belong to $I_k^\varepsilon$, thus \eqref{eq_IalphaOmegak} applies with $x'=x_k'$ and $t'=0$,
giving
\[
\mathcal I^\alpha(\Omega_k)
\leq \phi_k(z_k)^\alpha
\sin^\alpha\left(\frac{\pi\lambda}{2}\right)
-\lambda+\frac{3C_\varepsilon^\alpha}{L_k^\alpha},
\]
where $z_k:=\lambda x_k+(1-\lambda)x_k'$. 
Since $\sin t\leq t$, we have
\begin{equation}\label{gmadd:initialbound}
\mathcal I^\alpha(\Omega_k)
\leq \left(\frac{\pi\lambda}{2}\phi_k(z_k)\right)^\alpha
-\lambda+\frac{3C_\varepsilon^\alpha}{L_k^\alpha}.
\end{equation}
By \cite[Lemma 4.2]{GrieserJerison98},
$\|\phi_k'\|_{L^\infty(a_k,b_k)}\leq C/L_k$
for an absolute constant $C>0$, 
hence
\[
\phi_k(z_k)
\leq\phi_k(x_k')+\frac{C}{L_k}|z_k-x_k'|
=\lambda\left(1+\frac{C}{L_k}|x_k-x_k'|\right).
\]
To estimate the last distance, 
we first restrict $\lambda$ to $(0,e^{-1})$, then choose
$y_k\in(x_k,x_k')$ such that $\phi_k(y_k)=e^{-1}$.
By Propositions~\ref{prop: stime phi e u con delta}
and~\ref{prop: sviluppo h e f}, applied with the
fixed threshold $\delta=e^{-1}$, for some $\eps=\eps_{e^{-1}}>0$
\[
|y_k-x_k|\leq |I_k^{\varepsilon}|
\leq C_0L_k,
\]
with $C_0$ independent of $k$ and $\lambda$.
Moreover, $\log\phi_k$ is concave (see the proof of Lemma~\ref{lem:stima phi con coseno}), hence
\begin{align*}
-1=\log\phi_k(y_k)
&\geq \frac{x'_k-y_k}{x_k'-x_k}\log(\phi_k(x_k)) + \frac{y_k-x_k}{x_k'-x_k}\log(\phi_k(x'_k)) =
\frac{y_k-x_k}{x_k'-x_k}\log\lambda,
\end{align*}
which yields
\[
|x_k'-x_k|
\leq |y_k-x_k||\log\lambda|
\leq C_0L_k|\log\lambda|.
\]
Consequently, up to increasing $C$,
\begin{equation}\label{gmadd:phismall} 
\phi_k(z_k)\leq\lambda(1+C|\log\lambda|). 
\end{equation}
Combining this with \eqref{gmadd:initialbound} we obtain
\[
\mathcal I^\alpha(\Omega_k)
\leq
\left(
\frac{\pi}{2}\lambda^2
\bigl(1+C|\log\lambda|\bigr)
\right)^\alpha
-\lambda+\frac{3C_\varepsilon^\alpha}{L_k^\alpha}.
\]
Letting
$k\to\infty$, we conclude that
\[
\limsup_{k\to\infty}\mathcal I^\alpha(\Omega_k)
\leq
\lambda\left(
\left(\frac{\pi}{2}\right)^\alpha
\lambda^{2\alpha-1}
\bigl(1+C|\log\lambda|\bigr)^\alpha
-1
\right);
\]
since $\alpha>1/2$, the positive term inside
the brackets tends to zero as $\lambda\to 0$ and thus \eqref{gmadd:thinbound} follows by choosing $\lambda$ sufficiently small.

Now let $(\Omega_k)_k$ be maximizing, so that $\mathcal I^\alpha(\Omega_k)\to S(\alpha)$. Normalize the diameters to one and translate the domains into a fixed ball. By Blaschke Selection Theorem, any subsequence has a Hausdorff-convergent further subsequence. Its compact convex limit has diameter one, so an empty-interior limit would be a segment. 
For $1/2<\alpha\leq\alpha_{Lind}$, the disk gives $S(\alpha)=0$; this contradicts \eqref{gmadd:thinbound}. For $\alpha_{Lind}<\alpha\leq1$, the argument in the
proof of Theorem \ref{thm:existence_sup_inf},
based on \eqref{eq:stima finale limsup},
already excludes degenerate limits.

Sharpness is straightforward as already mentioned, by considering squeezing rectangles.
\end{proof}


\section{Existence for Lindqvist's conjecture and symmetrization benefits}
\label{sec_lind}



We are now ready to show that the \lq\lq existence" part in Lindqvist's conjecture is actually true.

\begin{proof}[Proof of Theorem \ref{thm:lindqvist conjecture}]
First, let us observe that in light of Theorem \ref{thm:existence_sup_inf} and recalling \eqref{eq:definition alpha*}, it holds
\begin{equation}\label{eq:definition equivalente alpha*}
    \alpha^*= \sup \Big\{ \alpha \in (0,1] \mid S(\alpha)=0\Big\} = \sup S^{-1}(0).
\end{equation}
Moreover it is known that there exist domains where $u_{\Omega}^{\alpha}$ is concave for some $\alpha>0$ (for instance the rectangle as $\alpha\leq1/2$ or the ball as $\alpha\leq \alpha_{Lind}$, see \cite[Theorem 3.9]{Lind94}); thus $S^{-1}(0)$ is nonempty in $(0,1]$, and hence $\alpha^*>0$. Consider now, by definition of supremum, $\alpha_n \to \alpha^*$, $\alpha_n \in S^{-1}(0)$. Hence, by Proposition \ref{prop: lipschitzianita S}, $0=S(\alpha_n) \to S(\alpha^*)$. Thus $\alpha^* \in S^{-1}(0)$. Moreover by \cite[Theorem 3.9]{Lind94}, $\alpha_{Lind}\leq\alpha^*$. Thus, by Theorem \ref{thm:existence_sup_inf}, there exists a domain $\Omega_{\alpha^*}$ for which $u_{\Omega_{\alpha^*}}$ is $\alpha^*$-concave. Finally by Proposition \ref{prop:-1<I<0}, $\alpha^*<1$. 
\end{proof}


As already mentioned in the Introduction, Theorem \ref{thm:lindqvist conjecture} shows only that a \lq\lq best" domain actually exists for $\alpha^*$, but gives no hint in regards of its shape. Having in mind that the optimal shape is thought to be the ball, in what follows we give a glimpse of such a property: namely, we show now that ``symmetrizing" improves concavity.
Let $\Omega \subset \R^d$ be bounded, convex and open, and let $\Omega^\star=B_R$ be the ball equimeasurable with $\Omega$, i.e. $|\Omega|=|B_R|$.
Let $u: \Omega \to \R$, $u> 0$, be bounded, continuous
and quasi-concave, i.e. the superlevel sets are convex; for $t\in\mathbb{R}$, define 
\[ A_t:=\{u>t\} \qquad \text{for } t\geq 0,
\]
and, for convenience, set $A_t:=\Omega$ for $t<0$. Observe that by the assumption on $u$, $A_t$ is convex for every $t>0$.
Again, $A_t^\star$ is the open ball centered at the origin such that $|A_t^\star|=|A_t|$.
The Schwarz rearrangement of $u$ is the radially symmetric decreasing function $u^\star: B_R \to \R$ defined by
\[u^\star(x):=\sup\{t\geq 0:x\in A_t^\star\}, \qquad \{u^\star>t\}=A_t^\star. \]
%
Since $\mathcal{C}_u$ and $\mathcal{C}_{u^\star}$ are defined on different sets,
the 
relation that we will prove is not a pointwise comparison, 
but rather a comparison of the global minima 
for fixed $\lambda$.
For this purpose, let us set
\[m_u(\lambda):=\inf_{x,y\in\Omega}\mathcal{C}_u(x,y,\lambda), \qquad \mathcal{I}_\Omega(u):=\inf_{0\leq\lambda\leq 1}m_u(\lambda). \]

\begin{proposition}[Symmetrization improves concavity]
\label{prop:schwarz}
For every $\lambda\in[0,1]$,
\[ 
m_{u^\star}(\lambda)\geq m_u(\lambda). \]
Consequently,
\[\mathcal{I}_{B_R}(u^\star)\geq \mathcal{I}_\Omega(u). \]
Moreover, for every $\alpha>0$, 
we have
\[
m_{(u^\star)^{\alpha}}(\lambda)\geq m_{u^\alpha}(\lambda), \qquad \mathcal{I}_{B_R}\bigl((u^\star)^\alpha\bigr)\geq \mathcal{I}_\Omega(u^\alpha).\]
\end{proposition}

\begin{proof}
It is enough to consider $0<\lambda<1$, since the concavity function vanishes for $\lambda=0,1$.
Fix $x,y\in B_R$ and set
\[a:=u^\star(x), \qquad b:=u^\star(y); \]
the claim is equivalent to
\begin{equation}\label{eq:schwarz-C} u^\star\bigl(\lambda x+(1-\lambda)y\bigr)\geq\lambda a+(1-\lambda)b+m_u(\lambda). 
\end{equation}
In view of the relation between $u^\star$ and the sets $A_t^\star$, it would be enough to show $\lambda x+(1-\lambda)y\in A_{\lambda a+(1-\lambda)b+m_u(\lambda)}^\star$, which on the other hand is slightly too strong. 
To handle strict and non-strict inequalities correctly, observe that, for every $\varepsilon>0$,
\[x\in A_{a-\varepsilon}^\star, \qquad y\in A_{b-\varepsilon}^\star;\]
we shall prove that
\[\lambda A_{a-\varepsilon}^\star+(1-\lambda)A_{b-\varepsilon}^\star\subset A_{\lambda a+(1-\lambda)b+m_u(\lambda)-\eps}^\star.\]
The conclusion will then follow by letting $\varepsilon\to 0$.

By the definition of $m_u(\lambda)$, for every $p\in A_{a-\varepsilon}$ and $q\in A_{b-\varepsilon}$,
\[u\bigl(\lambda p+(1-\lambda)q\bigr)\geq\lambda u(p)+(1-\lambda)u(q)+m_u(\lambda)>\lambda a+(1-\lambda)b-\varepsilon+m_u(\lambda),\]
and hence
\[\lambda A_{a-\varepsilon}+(1-\lambda)A_{b-\varepsilon}\subset A_{\lambda a+(1-\lambda)b+m_u(\lambda)-\eps}.\]
Therefore,
\[\bigl(\lambda A_{a-\varepsilon}+(1-\lambda)A_{b-\varepsilon}\bigr)^\star\subset A_{\lambda a+(1-\lambda)b+m_u(\lambda)-\eps}^\star.\]
By the Brunn--Minkowski inequality \cite[Theorem~7.1.1]{Schneider2014} applied to $A_{a-\varepsilon}$ and $A_{b-\varepsilon}$ we have
\[
\begin{aligned}
\bigl|\lambda A_{a-\varepsilon}+(1-\lambda)A_{b-\varepsilon}\bigr|^{1/d}
&\geq\lambda |A_{a-\varepsilon}|^{1/d}+(1-\lambda)|A_{b-\varepsilon}|^{1/d} \\
&=\lambda |A_{a-\varepsilon}^\star|^{1/d}+(1-\lambda)|A_{b-\varepsilon}^\star|^{1/d}.
\end{aligned}
\]
Since $A_{a-\varepsilon}^\star$ and $A_{b-\varepsilon}^\star$ are concentric balls, the right-hand side is the $d$-th root of the volume of $\lambda A_{a-\varepsilon}^\star+(1-\lambda)A_{b-\varepsilon}^\star$; indeed, if the two balls have radii $r$ and $s$, respectively, then
\[\lambda B_r+(1-\lambda)B_s=B_{\lambda r+(1-\lambda)s},\]
and writing $|B_\rho|=C\rho^d$, we obtain
\[ \bigl|\lambda B_r+(1-\lambda)B_s\bigr| = C\bigl(\lambda r+(1-\lambda)s\bigr)^d =\left(\lambda |B_r|^{1/d}+(1-\lambda)|B_s|^{1/d}\right)^d.\]
Consequently,
\[\left|\lambda A_{a-\varepsilon}^\star+(1-\lambda)A_{b-\varepsilon}^\star\right|\leq\left|\lambda A_{a-\varepsilon}+(1-\lambda)A_{b-\varepsilon}\right|. \]
Since the corresponding Schwarz symmetrizations are concentric balls, they are ordered by inclusion according to their volumes, thus,
\[\lambda A_{a-\varepsilon}^\star+(1-\lambda)A_{b-\varepsilon}^\star\subset\bigl(\lambda A_{a-\varepsilon}+(1-\lambda)A_{b-\varepsilon}\bigr)^\star\subset A_{\lambda a+(1-\lambda)b+m_u(\lambda)-\eps}^\star, \]
which is the announced claim. Since $\lambda x+(1-\lambda)y$ belongs to the first set, the definition of $u^\star$ yields
\[
u^\star\bigl(\lambda x+(1-\lambda)y\bigr)>\lambda a+(1-\lambda)b+m_u(\lambda)-\eps
\]
and letting $\varepsilon\to 0$, we obtain \eqref{eq:schwarz-C}.
Taking the infimum first over $x,y$ and then over $\lambda$ gives the global comparison.

Finally, since the function $\psi(s)=s^\alpha$ is increasing, we obtain $(\psi(u))^\star=\psi(u^\star)$. 
\end{proof}

Let us highlight again that, if $u_{\Omega}$ is the first Dirichlet eigenfunction, then $\mathcal{I}_{\Omega}(u_{\Omega})=\mathcal{I}(\Omega)$, while $\mathcal{I}_{B_R}(u_{\Omega}^\star)$ is generally \emph{not} $\mathcal{I}_{B_R}(u_{B_R})=\mathcal{I}(B_R)$, being not $u_{\Omega}^\star$ the first eigenfunction for $B_R$. Moreover observe that we can apply Proposition \ref{prop:schwarz} to $u_\Omega$ since $\log$-concavity implies quasi-concavity (see \cite[p. 688]{kennington}). Thus, while Proposition \ref{prop:schwarz} highlights that symmetrization improves concavity, it does not give a relation among $\mathcal{I}(\Omega)$ and $\mathcal{I}(\Omega^\star)$, which remains open. See anyway \cite{GM-Lind}.

\begingroup
\renewcommand{\addcontentsline}[3]{}

\section*{Fundings}
All the authors are members of INdAM-GNAMPA.
M. Gallo is supported by INdAM-GNAMPA Project
``Aspetti geometrici e qualitativi di equazioni ellittiche e paraboliche", codice CUP \#E53C25002010001\#.
R. Moraschi was partially funded by the LYSM lab of CNRS and INdAM and by PRIN 2022 project 2022R537CS $NO^3$, CUP F53D23002810006, granted by the MUR and funded by the European Union - Next Generation EU.

\section*{AI declaration}
The authors acknowledge the use of Anthropic Claude Opus 5 and OpenAI GPT-6 as AI tools for detecting typos and mistakes and for bibliographic verifications and cross-checks, as well as for assistance in preparing TikZ code for images. All mathematical arguments and proofs in the final manuscript were checked and written by the authors, who retain full responsibility for the whole content.
\endgroup
\printbibliography


\enlargethispage{1\baselineskip}

\end{document}